\documentclass[11pt,reqno,a4paper]{amsart}
\usepackage{amsmath,amssymb,mathtools,array,booktabs}
\usepackage[no-math]{fontspec}
\usepackage[hmargin=27mm,vmargin=24mm]{geometry}
\usepackage{microtype,graphicx}
\AddToHook{shipout/before}{%
  \setbox\ShipoutBox=\hbox{\scalebox{.9963}{\box\ShipoutBox}}%
}
\usepackage{enumitem,xcolor}
\usepackage[hyperfootnotes=false]{hyperref}
\definecolor{refblue}{rgb}{0,0,.45}
\hypersetup{
  colorlinks=true,linkcolor=refblue,citecolor=refblue,urlcolor=blue,
  pdftitle={Endpoint Estimates for Higher Dimensional Marcinkiewicz Integral Operators},
  pdfauthor={Jiecheng Chen, Dashan Fan, Fengyou Sun and Dang Zheng},
  bookmarksnumbered=true,bookmarksopen=false
}
\allowdisplaybreaks[2]
\DeclareMathVersion{front}
\SetSymbolFont{operators}{front}{OT1}{lmr}{m}{n}
\SetSymbolFont{letters}{front}{OML}{lmm}{m}{it}
\SetSymbolFont{symbols}{front}{OMS}{lmsy}{m}{n}

\numberwithin{equation}{section}
\newtheorem{theorem}{Theorem}[section]
\newtheorem{lemma}[theorem]{Lemma}
\newtheorem{proposition}[theorem]{Proposition}
\theoremstyle{remark}
\newtheorem{remark}[theorem]{Remark}
\newcommand{\R}{\mathbb{R}}
\newcommand{\Z}{\mathbb{Z}}
\newcommand{\T}{\mathbb{T}}
\newcommand{\E}{\mathbb{E}}
\newcommand{\Pp}{\mathbb{P}}

\newcommand{\ind}{\mathbf{1}}
\newcommand{\Sphere}{\mathbb{S}}
\DeclareMathOperator{\supp}{supp}
\DeclareMathOperator{\dist}{dist}

\newcommand{\runningtitle}{HIGHER-DIMENSIONAL MARCINKIEWICZ INTEGRALS}

\begin{document}
\markboth{\runningtitle}{\runningtitle}
\thispagestyle{plain}

\begingroup
\centering
\vspace*{25.62pt}
\microtypesetup{protrusion=false}
{\fontsize{12.5}{15.56}\selectfont\bfseries\spaceskip=4.25pt
Endpoint Estimates for Higher Dimensional\\
Marcinkiewicz Integral Operators\par}
\vspace{6.55pt}
Jiecheng Chen, Dashan Fan, Fengyou Sun and Dang Zheng\par
\endgroup

\begingroup
\Small
\vspace{33.9pt}
\leftskip=37.15pt \rightskip=31.35pt
\microtypesetup{protrusion=false}
\mathversion{front}
\lineskiplimit=-2pt
\noindent\textsc{Abstract.}\quad
We study the endpoint bounds for rough Marcinkiewicz integral operators,
with emphasis on the transition from the plane to dimensions $n\ge 3$.
First, we show that the planar weak type $(1,1)$ theorem for mean-zero
kernels in the spherical Hardy space $H^1(S^1)$ fails in every dimension
$n\ge 3$. Second, for mean-zero kernels in $L(\log L)^\alpha(S^{n-1})$,
$1/2\le\alpha\le 1$, we prove a distributional estimate on
$L(\log L)^{2(1-\alpha)}(\R^n)$. At $\alpha=1$ it recovers the weak type
$(1,1)$ theorem of Fan and Sato. Together with the planar theorem, these
results give a precise dimensional dichotomy for the spherical $H^1$
condition. They leave open the pure weak type $(1,1)$ question under
$L(\log L)^\alpha$, $1/2\le\alpha<1$, in dimensions three and higher.\par
\endgroup

\begingroup
\renewcommand{\thefootnote}{}
\mathversion{front}
\footnotetext{\hangindent=15.6pt\hangafter=1\hspace{4.05pt}\textit{Key words and phrases.}\hspace{6.8pt}
Marcinkiewicz integrals, weak type $(1,1)$, Hardy spaces, atomic decomposition,
logarithmic integrability.}
\endgroup
\vspace{62.1pt}

\section{Introduction and main results}\label{sec:1}
\subsection{Background}\label{sec:1.1}
The Marcinkiewicz integral originated in Marcinkiewicz's work on
differentiation~\cite{12}; see also Stein's account of square
functions~\cite{17}. We study Stein's higher-dimensional
operator~\cite{16}. Throughout, $n\ge2$, $\sigma$ denotes probability
surface measure on $\Sphere^{n-1}$, and $\omega_{n-1}$ denotes its
unnormalized area. For $\Omega\in L^1(\Sphere^{n-1})$ with
$\int_{\Sphere^{n-1}}\Omega\,d\sigma=0$, define
\begin{align}
  A_t^\Omega f(x)
    &=\frac{1}{\omega_{n-1}t}\int_{|y|\le t}
      \frac{\Omega(y/|y|)}{|y|^{n-1}}f(x-y)\,dy \notag\\
    &=\int_{\Sphere^{n-1}}\int_0^1\Omega(p)f(x-tvp)\,dv\,d\sigma(p),
      \qquad t>0. \label{eq:1.1}
\end{align}
For measurable $I\subset(0,\infty)$, set
\begin{equation}\label{eq:1.2}
  \mu_{\Omega,I}f(x)=
    \left(\int_I\lvert A_t^\Omega f(x)\rvert^2\frac{\,dt}{t}\right)^{1/2},
  \qquad \mu_\Omega=\mu_{\Omega,(0,\infty)}.
\end{equation}
The endpoint question asks when there is a finite $C_\Omega$ such that
\begin{equation}\label{eq:1.3}
  \lVert\mu_\Omega f\rVert_{L^{1,\infty}(\R^n)}
    :=\sup_{\lambda>0}\lambda|\{x\in\R^n:\mu_\Omega f(x)>\lambda\}|
    \le C_\Omega\|f\|_{L^1(\R^n)}.
\end{equation}
We use $X\lesssim Y$ for $X\le CY$, with the dependence of $C$ stated
in context, and $X\simeq Y$ when both inequalities hold.

For smooth kernels, the $L^p$ theory goes back to Stein~\cite{16} and
Benedek, Calder\'on and Panzone~\cite{3}. For rough mean-zero kernels,
either of the conditions
\[
  \int_{\Sphere^{n-1}}\lvert\Omega\rvert\log^{1/2}(e+|\Omega|)\,d\sigma<\infty,
  \qquad\text{or}\qquad \Omega\in H^1(\Sphere^{n-1})
\]
implies $L^p$ boundedness for $1<p<\infty$. Walsh~\cite{19} proved
the $p=2$ result under the first condition and established sharpness
of the exponent $1/2$ in the logarithmic scale; Al-Salman, Al-Qassem,
Cheng and Pan~\cite{2} obtained the full range. For the Hardy-space
condition see Ding, Fan and Pan~\cite{8} and Xu, Chen and Ying~\cite{20}.
Lu~\cite{11} surveys this theory. Product-space developments appear
in~\cite{1,4}.

We use the atomic Hardy space of Coifman and Weiss~\cite{7}; see also
Ricci and Weiss~\cite{13}. A cancellative atom $b$ associated with a
geodesic cap $B\subset\Sphere^{n-1}$ satisfies
\[
  \supp b\subset B,\qquad \int_{\Sphere^{n-1}}b\,d\sigma=0,
  \qquad \|b\|_{L^\infty}\le\sigma(B)^{-1}.
\]
The whole sphere and the constant atom $1$ are allowed. The
$H^1(\Sphere^{n-1})$ norm is the infimum of $\sum_i\lvert c_i\rvert$ over
atomic expansions $\Omega=\sum_i c_i b_i$ converging in $L^1$.

At $p=1$, Fan and Sato~\cite{9} proved \eqref{eq:1.3} in every dimension
under $\Omega\in L\log L(\Sphere^{n-1})$. An endpoint result under
a block-space condition appears in~\cite{6}. The small-cap example
illustrates the gap between $L\log L$ and atomic control: if $b$ takes
the values $\pm\sigma(B)^{-1}$ on two halves of $B$ of equal measure
and vanishes elsewhere, then
\[
  \|b\|_{H^1}\lesssim 1,\qquad
  \int_{\Sphere^{n-1}}\lvert b\rvert\log(e+|b|)\,d\sigma\simeq\log(e+\sigma(B)^{-1}).
\]

There is a parallel endpoint problem for the homogeneous singular integral
\[
  T_\Omega f(x)=\mathrm{p.\,v.}\int_{\R^n}
  \frac{\Omega(y/|y|)}{|y|^n}f(x-y)\,dy.
\]
The $L\log L$ endpoint theorem is due to Seeger~\cite{14};
Tao~\cite{18} gave a homogeneous-group extension. Stefanov~\cite{15}
treated planar sums of atoms on almost disjoint arcs of comparable
length. For general spherical $H^1$ kernels, Lai and Mi~\cite{10}
constructed counterexamples in every $n\ge2$; for odd kernels see
Zheng~\cite{21}.

\subsection{The planar endpoint theorem and the higher-dimensional questions}
\label{sec:1.2}
The predecessor of the present paper~\cite{5} established the following
planar results. If $\Omega\in H^1(\Sphere^1)$ has mean zero, then
\begin{equation}\label{eq:1.4}
  \lVert\mu_\Omega f\rVert_{L^{1,\infty}(\R^2)}
  \le C\|\Omega\|_{H^1(\Sphere^1)}\|f\|_{L^1(\R^2)},
\end{equation}
with an absolute constant $C$. If $\Omega\in L(\log L)^{1/2}(\Sphere^1)$
has mean zero, the analogous weak type $(1,1)$ estimate holds with a
constant comparable to $1+\|\Omega\|_{L(\log L)^{1/2}}$. There is no
smoothness or parity restriction. Moreover, the two kernel classes are
incomparable, even on the circle: there are mean-zero even functions
\[
  F\in H^1(\Sphere^1)\setminus L(\log L)^{1/2}(\Sphere^1),\qquad
  G\in L(\log L)^{1/2}(\Sphere^1)\setminus H^1(\Sphere^1).
\]
Thus the planar theorem does not settle either higher-dimensional endpoint problem.

This paper addresses both. First, we quantify the input cost incurred
when the angular $L\log L$ hypothesis is weakened. Second, we show that
atomic cancellation alone ceases to suffice as soon as the sphere has
two independent tangent directions. Our higher-dimensional counterexamples
also satisfy $\int\lvert\Omega\rvert\log^\gamma(e+|\Omega|)\,d\sigma=\infty$
for every $\gamma>0$; hence they do not answer the weak type question
under $L(\log L)^{1/2}$.

\subsection{An angular--input trade-off}\label{sec:1.3}
For $\alpha\ge0$, put
\[
  \Phi_\alpha(v)=v\log^\alpha(2+v),\qquad v\ge0,
\]
and let $\lVert\,\cdot\,\rVert_{\Phi_\alpha}$ be the Luxemburg norm
\[
  \|F\|_{\Phi_\alpha}=\inf\left\{a>0:\int\Phi_\alpha(|F|/a)\le 1\right\},
\]
with the underlying measure specified by the domain.
Write $\log_+v=\max\{0,\log v\}$.

\begin{theorem}[Angular--input trade-off]\label{thm:1.1}
Let $1/2\le\alpha\le1$, $\delta=2(1-\alpha)$, and
$A=\|\Omega\|_{\Phi_\alpha}$. For every $f\in L^1(\R^n)$ and $\lambda>0$,
\begin{equation}\label{eq:1.5}
  |\{x\in\R^n:\mu_\Omega f(x)>\lambda\}|
  \le C_n\int_{\R^n}\frac{A|f(x)|}{\lambda}
  \left(1+\log_+\frac{A|f(x)|}{\lambda}\right)^\delta\,dx.
\end{equation}
\end{theorem}

At $\alpha=1$, \eqref{eq:1.5} recovers the Fan--Sato weak type theorem.
At $\alpha=3/4$, the input cost is a square root of a logarithm; at
$\alpha=1/2$, it is one full logarithm. The exponent $2(1-\alpha)$ is
an upper bound supplied by the proof; its optimality is not claimed.
The proof starts from an angular level decomposition related to the
planar argument in~\cite{5}, but the dimensional reduction and the
directional distribution argument are valid without angular geometry.
In particular, Theorem~\ref{thm:1.1} leaves the pure weak type $(1,1)$
question below $\alpha=1$ unresolved in dimensions three and higher.

\subsection{Failure of the spherical \texorpdfstring{$H^1$}{H¹} condition for
  \texorpdfstring{$n\ge 3$}{n ≥ 3}}\label{sec:1.4}
Write $J\Omega(p)=\Omega(-p)$, and let $P$ range over polynomials on
$\R^n$ of total degree at most $L$.

\begin{theorem}[Failure for a fixed kernel]\label{thm:1.2}
Let $n\ge3$, let $V\subset\Sphere^{n-1}$ be an open cap centered at
$v_0$, and let $L\ge1$ be an integer. There is a real
$\Phi\in H^1(\Sphere^{n-1})$, smooth on $\Sphere^{n-1}\setminus\{v_0\}$,
such that
\[
  \supp\Phi\subset V,\qquad \supp\Phi\cap\supp J\Phi=\varnothing,
  \qquad\|\Phi\|_{L^1}=1,
\]
and
\[
  \int_{\Sphere^{n-1}}\Phi(p)P(p)\,d\sigma(p)=0\qquad(\deg P\le L).
\]
There exist a nonnegative $f\in L^1(\R^n)$ and a set $X$ of full
measure in $\R^n$ such that, for every real pair $(\alpha,\beta)\ne(0,0)$,
the kernel $\Omega=\alpha\Phi+\beta J\Phi$ satisfies
\begin{equation}\label{eq:1.6}
  \sup_{\substack{g\in C_c^\infty(\R^n),\,g\ge0\\ \|g\|_1=1}}
  \lVert\mu_{\Omega,(0,1)}g\rVert_{L^{1,\infty}(\R^n)}=\infty
\end{equation}
and
\begin{equation}\label{eq:1.7}
  \int_0^a\lvert A_t^\Omega f(x)\rvert^2\frac{\,dt}{t}=\infty
  \qquad (x\in X,\ a>0).
\end{equation}
In particular, $\Omega$ may be chosen either odd or even, with the same
$f$ and $X$: take
\[
  \Omega_{\mathrm{odd}}=\frac{\Phi-J\Phi}{2},\qquad
  \Omega_{\mathrm{even}}=\frac{\Phi+J\Phi}{2}.
\]
Both kernels have $L^1$ norm one, belong to $H^1(\Sphere^{n-1})$,
and annihilate the same polynomial moments.
\end{theorem}

Together with \eqref{eq:1.4}, Theorem~\ref{thm:1.2} gives the dimensional
dichotomy
\begin{equation}\label{eq:1.8}
  \sup_{\substack{\|\Omega\|_{H^1(\Sphere^{n-1})}\le1\\ \int\Omega\,d\sigma=0}}
  \sup_{\|f\|_{L^1(\R^n)}\le1}
  \lVert\mu_\Omega f\rVert_{L^{1,\infty}(\R^n)}<\infty\quad\Longleftrightarrow\quad n=2.
\end{equation}
For $n\ge3$, normalizing the single function $\Phi$ in $H^1$ already makes
the inner supremum infinite.

The next result isolates the mechanism at one angular scale.

\begin{theorem}[Equal caps]\label{thm:1.3}
Let $n\ge3$, let $V$ be an open cap in $\Sphere^{n-1}$, and fix integers
$L,m\ge1$. Put $N=2^m$. For every $\eta>0$, there exist pairwise
disjoint caps $B_1,\ldots,B_N\subset V$ of a common radius less than
$\eta$ and real functions $A_d\in C^\infty(\Sphere^{n-1})$ such that,
for $1\le d\le N$,
\[
  \supp A_d\subset B_d,\qquad \|A_d\|_1=1,\qquad
  \|A_d\|_\infty\le C_{n,L}/\sigma(B_d),
\]
and
\[
  \int_{\Sphere^{n-1}} A_d(p)P(p)\,d\sigma(p)=0\qquad(\deg P\le L).
\]
Set $W=N^{-1}\sum_{d=1}^N A_d$. For each of the three choices
\[
  \Omega=W,\qquad \Omega=(W-JW)/2,\qquad\Omega=(W+JW)/2,
\]
one has $\|\Omega\|_{H^1(\Sphere^{n-1})}\le C_{n,L}$ and there is a
nonnegative $g\in C_c^\infty(\R^n)$ with $\|g\|_1=1$ such that
\begin{equation}\label{eq:1.9}
  \lVert\mu_{\Omega,(0,1)}g\rVert_{L^{1,\infty}(\R^n)}\ge c_{n,L}\sqrt{\log N}.
\end{equation}
The same $W$ works for all three choices. The test $g$ may depend on the
choice. The odd and even kernels use $2N$ caps, including the antipodal
images.
\end{theorem}

\subsection{Angular separation in the plane and in higher dimensions}
\label{sec:1.5}
We record three geometric comparisons that explain why the planar argument
does not extend verbatim. Detailed proofs are given in Appendix~\ref{sec:B}.

\subsubsection*{Cancellation on one cap}
The Fourier multiplier of $A_t^b$, with phase $e^{-2\pi ix\cdot\xi}$,
is $m_b(t\xi)$, where
\begin{equation}\label{eq:1.10}
  a(y)=\int_0^1e^{-2\pi ivy}\,dv,\qquad
  m_b(\xi)=\int_{\Sphere^{n-1}}b(p)a(\xi\cdot p)\,d\sigma(p).
\end{equation}
If $b$ is a cancellative atom on a cap of radius $\delta$ centered at $p_0$,
then $\|b\|_1\le1$ and $|a'|\le\pi$ give
\begin{equation}\label{eq:1.11}
  |m_b(t\xi)|=\lvert\int b(p)\big[a(t\xi\cdot p)-a(t\xi\cdot p_0)\big]
  \,d\sigma(p)\rvert\le\min\{1,\pi t|\xi|\delta\}.
\end{equation}
One also has the full $L^2$ square-function bound
\[
  \int_0^\infty\lVert A_t^\Omega f\rVert_2^2\frac{\,dt}{t}
  \lesssim \|\Omega\|_{H^1}^2\|f\|_2^2,\qquad \int\Omega\,d\sigma=0,
\]
by~\cite{8,20}. The dimensional difference becomes visible when many
atoms act on different inputs.

\subsubsection*{A sum over disjoint caps}
Take $N$ disjoint caps of equal radius $\delta$ and a smooth atom $b_d$
on each cap, with moments through degree $L$. Let $C_N$ be the least
constant, uniform over radii, atoms and inputs, in
\begin{equation}\label{eq:1.12}
  \int_1^2\lVert\sum_{d=1}^N A_t^{b_d}h_d\rVert_2^2\frac{\,dt}{t}
    \le C_N\sum_{d=1}^N\lVert h_d\rVert_2^2.
\end{equation}
Then
\begin{equation}\label{eq:1.13}
  C_N\lesssim 1\quad(n=2),\qquad C_N\simeq N\quad(n\ge3),
\end{equation}
with constants possibly depending on $n,L$. In the plane, fix $\xi\ne0$
and put $r=t|\xi|\delta$. Group arcs according to their distance from
the two points of $\Sphere^1\cap\xi^\perp$, in intervals $[j\delta,(j+1)\delta)$.
Disjointness gives at most a bounded number of arcs in each group.
For $j\ge2$, \eqref{eq:1.11} and $|a(y)|\le(\pi|y|)^{-1}$ yield
\[
  \sum_d \lvert m_{b_d}(t\xi)\rvert^2\lesssim 1+
  \sum_{j\ge2}\min\{r^2,(jr)^{-2}\}\lesssim 1.
\]
Cauchy--Schwarz in $d$, Plancherel in $x$, and integration in $1\le t\le2$
prove the planar bound. For the full time range and sparse planar families
see~\cite[Lemmas 2.1 and 2.2]{5}.

In higher dimensions, the first group alone can contain arbitrarily many
centers. For a unit vector $e$, the equator $\Sphere^{n-1}\cap e^\perp$
is a copy of $\Sphere^{n-2}$. Packing disjoint caps and covering by caps
of twice the radius give
\[
  \max\{\#E:E\subset\Sphere^{n-1}\cap e^\perp,\
  \dist(p,q)\ge 2\delta\ (p,q\in E,\ p\ne q)\}\simeq\delta^{2-n}.
\]
The construction of Section~\ref{sec:7} places cap centers on such an
equator and makes all multipliers agree on a ray, yielding the lower
bound in \eqref{eq:1.13}.

\subsubsection*{Two radial variables}
For linearly independent $p,q\in\Sphere^{n-1}$, the map
$(r,u)\mapsto rp-uq$ has rank two in every dimension, but
\[
  n=2:\quad \,dx=\lvert\det(p,q)\rvert\,dr\,du,\qquad
  n\ge3:\quad \dim(\operatorname{span}\{p,q\}^\perp)=n-2.
\]
Let $b=\sum_Q b_Q$, where the $Q$ are finitely many disjoint cubes of
side $\rho\le1/2$, $b_Q=0$ off $Q$, $\int b_Q=0$, and $\|b_Q\|_1\le\lambda|Q|$.
For angular weights supported in $[1,2]^2$ with
$|W|+|\nabla_{r,u}W|\le D$, define
\[
  \mathcal U b(x)=\iint_{\Sphere^{n-1}\times\Sphere^{n-1}}\int_1^2\int_1^2
  W_{p,q}(r,u)b(x-rp+uq)\,dr\,du\,d\sigma(p)\,d\sigma(q).
\]
The bounds in the two cases are
\[
  n=2:\quad \|\mathcal U b\|_\infty\lesssim D\lambda\sqrt{\rho},
\]
whereas for $n\ge3$ suitable data with fixed $D,\lambda$ give
$\|\mathcal U b\|_\infty\gtrsim 1$ as $\rho\downarrow0$. The planar bound
is the fixed-smoothness case of~\cite[Lemma 2.3]{5}; in higher dimensions
a weight selects planes avoiding the positive parts of all $b_Q$.

A related comparison concerns two caps of radius $\delta$ with orthogonal
centers. For the annular kernels, boxes and inputs of
Proposition~\ref{thm:B.3}, the best pairing bound is
\[
  \sup\frac{|\langle L_{a_1}*b,L_{a_2}*b'\rangle|_{L^2(\,dx\,dt/t)}}
             {\lambda\|b'\|_1}
  \lesssim\delta^2\quad(n=2),\qquad \gtrsim 1\quad(n\ge3).
\]
The planar estimate parallels~\cite[Lemma 2.4]{5}: after $z=rp-uq$,
subtracting an affine Taylor polynomial uses the angular moments and
costs $C\delta^2$. The higher-dimensional example uses a common
oscillation perpendicular to both centers.

\subsection{Organization}\label{sec:1.6}
Sections~\ref{sec:2}--\ref{sec:4} prove Theorem~\ref{thm:1.1}.
Sections~\ref{sec:5}--\ref{sec:8} prove Theorem~\ref{thm:1.3}.
Sections~\ref{sec:9}--\ref{sec:10} combine infinitely many cap families
into one kernel and construct a common input, proving Theorem~\ref{thm:1.2}.
Appendix~\ref{sec:A} contains the finite induction used in the
counterexample. Appendix~\ref{sec:B} proves the angular comparisons
described above.

The counterexample uses the finite conditional-expectation construction of
Lai and Mi~\cite[Sections 3 and 4]{10}. To realize a square sum inside
$\mu_\Omega$, we choose disjoint intervals $[t_j,2t_j]$, so that
\[
  (\mu_\Omega f)^2\ge\sum_j\int_1^2\lvert A_{\tau t_j}^\Omega f\rvert^2\frac{\,d\tau}{\tau}.
\]
One tangent coordinate determines the time interval; moving the cap centers
along an equator in a second direction implements the frequency comparisons.
The exact phase calculation in~\eqref{eq:7.9} separates the two effects.
The construction is independent of the planar positive theorem.

\section{A reduction valid for arbitrary angular data}\label{sec:2}

Throughout Sections~\ref{sec:2}--\ref{sec:4}, all constants may depend on $n$.
Write $\Phi=\Phi_{1/2}$, so that $\Phi(v)=v\sqrt{\log(2+v)}$, and
$\mathcal{H}=L^2((0,\infty),\,dt/t)$, or the corresponding space on a
specified time interval.

\subsection{The \texorpdfstring{$L^2$}{L²} bound and a Calder\'on--Zygmund decomposition}\label{sec:2.1}
By homogeneity, begin with $\int_{\Sphere^{n-1}}\Phi(|\Omega|)\,d\sigma\le 1$.
For a unit vector $e$, spherical coordinates give the strip estimate
\begin{equation}\label{eq:2.1}
  \sigma\{\theta\in\Sphere^{n-1}:|\theta\cdot e|\le u\}\lesssim u,
  \qquad 0<u\le 1.
\end{equation}
The multiplier of $A_t^\Omega$ at frequency $\xi$ is bounded by
$Ct|\xi|$ for $t|\xi|\le 1$, by cancellation. At larger arguments,
Minkowski's inequality in $\,dt/t$ and
\[
  \lvert\int_0^1 e^{-iuv}\,dv\rvert\le\min\{1,2/|v|\}
\]
give the bound
\[
  \int_{\Sphere^{n-1}}\lvert\Omega(\theta)\rvert
  \sqrt{\log(2+|\theta\cdot e|^{-1})}\,d\sigma(\theta)\lesssim 1,
  \qquad e=\xi/|\xi|,
\]
for its $\mathcal{H}$-norm. Indeed, where $|\Omega|\ge|\theta\cdot e|^{-1/2}$,
the logarithm is dominated by $\log(2+|\Omega|)$, and one uses the normalized
$\Phi$-integral; elsewhere one sums the strip bound on dyadic bands.
Plancherel's theorem therefore proves
\begin{equation}\label{eq:2.2}
  \|\mu_\Omega\|_{2\to 2}\lesssim 1.
\end{equation}

Use the dyadic Calder\'on--Zygmund decomposition of $f$ at height $\lambda$.
The maximal cubes $Q$ with average of $|f|$ above $\lambda$ are disjoint
and satisfy $|Q|\le\lambda^{-1}\int_Q\lvert f\rvert$. If $\widetilde Q$ is the dyadic
parent of such a maximal cube, maximality gives
\[
  \int_Q\lvert f\rvert\le\int_{\widetilde Q}\lvert f\rvert\le\lambda|\widetilde Q|=2^n\lambda|Q|.
\]
Consequently, $|f_Q|\le 2^n\lambda$, where $f_Q$ is the average of $f$ on
$Q$. Put
\[
  b_Q=(f-f_Q)\ind_Q,\qquad M_Q=\|b_Q\|_1,\qquad
  B_m=\sum_{\ell(Q)=2^m}b_Q.
\]
The preceding parent-cube estimate yields both
\begin{equation}\label{eq:2.3}
  M_Q\le 2\int_Q\lvert f\rvert\le 2^{n+1}\lambda|Q|
\end{equation}
and $\sum_Q M_Q\le 2\|f\|_1$. With $B=\sum_m B_m$, the good part $g=f-B$
satisfies $\|g\|_1\le\|f\|_1$ and $\|g\|_\infty\le 2^n\lambda$, hence
$\|g\|_2^2\lesssim\lambda\|f\|_1$. Its contribution follows from
\eqref{eq:2.2} and Chebyshev's inequality.

For angular $a$, write
\[
  K_t^a(z)=\frac{a(z/|z|)}{t|z|^{n-1}}\ind_{\{t<|z|\le 2t\}}(z),
  \qquad A_t^a=\sum_{k<0}2^k K_{2^kt}^a.
\]
Minkowski's inequality reduces the bad part to estimates for $K_t^\Omega*b_Q$.
For $t\in I_j=[2^j,2^{j+1})$ and $x$ outside $\bigcup_Q32Q$, only scales
$s=j-m\ge 1$ contribute.

\subsection{The far-scale estimate}\label{sec:2.2}

\begin{lemma}[Far scales]\label{thm:2.1}
Let $s\ge 1$, $\|a\|_\infty\le 2^{s/16}$, and $\|a\|_1\le 1$. The function
equal to $K_t^a*B_{j-s}$ on $I_j$ is a sum $U+V$ with
\begin{equation}\label{eq:2.4}
  \|U\|_{L^2_x(\mathcal{H})}\lesssim 2^{-3s/16}(\lambda\|f\|_1)^{1/2},
  \qquad \|V\|_{L^1_x(\mathcal{H})}\lesssim 2^{-s/16}\|f\|_1.
\end{equation}
No cancellation of $a$ is needed.
\end{lemma}

\begin{proof}
Rescale $x$ by $2^j$ and $t$ by $2^j$ on each block, so that $1\le t<2$ and
the cubes have side $d=2^{-s}$. Write $B$ for the rescaled input and $M$ for
its total mass; the cube masses below are likewise the rescaled ones.
Smooth $\ind_{[1,2]}(u)$ in the representation
\[
  \int_{\Sphere^{n-1}}\int a(\theta)B(x-tu\theta)\,du\,d\sigma(\theta)
\]
by convolution with a smooth probability bump of radius $2^{-s/8}/8$,
obtaining $w$. The discarded spatial kernel has
$L^1_x(L^2_{t\in[1,2]})$-norm $O(2^{-s/16})$, since for fixed $|x|\simeq 1$
the transition occupies $t$-length $O(2^{-s/8})$. The smoothed kernel has
bounded mixed norm and
\[
  \|w^{(N)}\|_1\lesssim 2^{Ns/8}.
\]

Let $P$ be a smooth spatial low pass with symbol $\chi(2^{-3s/4}\xi)$,
where $\chi=1$ on the unit ball and vanishes outside twice that ball.
Cube cancellation and the $L^1$-norm of the gradient of its kernel give
\[
  \|PB\|_1\lesssim d\,2^{3s/4}M=2^{-s/4}M.
\]
This handles the low frequencies in $V$.

Partition the sphere into cells of diameter at most $d/16$, with
$d/32$-separated centers $e_\nu$, using a maximal net and nearest centers.
Denote the smoothed convolution on a cell by $T_{\nu,t}$, and put
$D=2^{-s/2}$. Split $(I-P)T_{\nu,t}B$ with the multiplier
\[
  q_\nu(\xi)=\chi_0\left(\frac{\xi\cdot e_\nu}{D|\xi|}\right),
\]
where $\chi_0$ is smooth, equals one on $[-1,1]$, and vanishes outside
$[-2,2]$. At any nonzero frequency at most $C_nDd^{1-n}$ such cutoffs
overlap, by the strip bound and packing. The kernel on one cell has
absolute value at most $\|a\|_\infty$ in a tube of length $O(1)$ and
radius $O(d)$. Such a tube meets only $O(d^{-1})$ disjoint cubes of side
$d$: there are $O(1)$ contributing cubes in each of $O(d^{-1})$ successive
cross-sections. Their total volume is therefore $O(d^{n-1})$. Together
with \eqref{eq:2.3}, this yields
\[
  \|T_{\nu,t}B\|_\infty\lesssim\|a\|_\infty\lambda d^{n-1},\qquad
  \sum_\nu\lVert T_{\nu,t}B\rVert_1\lesssim\|a\|_\infty M.
\]
Plancherel, the overlap bound, and Cauchy--Schwarz estimate the squared
mixed $L^2$-norm of the sum of the $q_\nu$ parts by a constant multiple of
\[
  Dd^{1-n}\sum_\nu\lVert T_{\nu,t}B\rVert_\infty\|T_{\nu,t}B\|_1
  \lesssim D\|a\|_\infty^2\lambda M.
\]
Since $D=2^{-s/2}$ and $\|a\|_\infty^2\le 2^{s/8}$, this gives $U$.

For the complementary part, decompose $1-P$ by telescoping smooth cutoffs
into annuli $|\xi|\simeq R=2^{3s/4+k}$, $k\ge 0$. On the support of
$1-q_\nu$, and for $\theta$ in the cell, $|\xi\cdot\theta|\gtrsim RD$.
At fixed $\theta$, the radial multiplier is $w(t\xi\cdot\theta)$, with
Fourier convention $e^{-ix\cdot\xi}$. In $\eta=\xi/R$, every derivative
through order $l=n+1$ of the full annular symbol is bounded by
\[
  C_{n,N}R^l\left(\frac{2^{s/8}}{RD}\right)^N.
\]
Indeed, cutoff derivatives cost at most $D^{-l}\le R^l$, and integration
by parts $N$ times applies also to $u^bw^{(b)}(u)$ for $b\le l$.
Fourier inversion and $l$ integrations by parts bound the kernel by this
quantity times $C_nR^n(1+R|x|)^{-l}$, uniformly in $t$. Choose
$N=8(n+l+2)$. Since $RD=2^{s/4+k}$, even after allowing the conservative
factor $R^{n+l}$, the $k$th mixed kernel norm is $O(2^{-2s-k})$. Summing
over $k$ therefore gives $O(2^{-s})$. Integrate against $|a|$ and convolve
with $B$ to finish $V$. Restoring scale multiplies spatial integrals by
$2^{jn}$ and cancels the mass rescaling. Sum the squares for $U$ over
disjoint time blocks and use the triangle inequality for $V$.
\end{proof}

\subsection{The remaining square-sum estimate}\label{sec:2.3}
More generally, decompose
\begin{equation}\label{eq:2.5}
  \Omega=\sum_i c_i a_i,
\end{equation}
where $c_i\ge 0$, $\|a_i\|_1\le 1$, $\|a_i\|_\infty\le 2^{S_i/16}$, and
$S_i\ge 1$ are integers. Set
\[
  W=\sum_i c_i\sqrt{S_i}.
\]
For $y\in Q$, let
\[
  J_i(y)=\{\log_2\ell(Q)+1,\ldots,\log_2\ell(Q)+S_i\},
\]
and set $b_0=\sum_Q\lvert b_Q\rvert$. Put $J_i(y)=\varnothing$ off the cubes,
and define
\[
  H_j^a(z)=2^{-jn}|a(z/|z|)|\ind_{\{2^j\le |z|\le 2^{j+2}\}}(z),
\]
\begin{equation}\label{eq:2.6}
  B_j(x)=\sum_i c_i\int b_0(y)\ind_{J_i(y)}(j)H_j^{a_i}(x-y)\,dy.
\end{equation}
The intermediate contribution is at most $\sqrt{\log 2}\,\|(B_j)_j\|_{\ell^2}$.
For the far contribution, apply Lemma~\ref{thm:2.1} for $s>S_i$ and sum
by Minkowski's inequality. All rearrangements hold in $L^1$ on each fixed
time block because $\sum_i c_i<\infty$ and $\sum_Q M_Q<\infty$; equivalently,
one can truncate the sums and pass to the limit by Fatou's lemma. Thus,
when $W\lesssim 1$, it suffices to show
\begin{equation}\label{eq:2.7}
  |\{x:\|(B_j(x))_j\|_{\ell^2}>\lambda\}|\lesssim\|f\|_1/\lambda.
\end{equation}

Every normalized kernel has such a decomposition. Take
\[
  E_i=\{2^i\le\log_2(2+|\Omega|)<2^{i+1}\}\qquad(i\ge 0),
\]
\[
  c_i=2^{-2^i}+\int_{E_i}\lvert\Omega\rvert\,d\sigma,\qquad
  a_i=c_i^{-1}\Omega\ind_{E_i},\qquad S_i=64\cdot 2^i.
\]
Then $2^i+2^{i+1}\le S_i/16$ and
\[
  W\lesssim 1+\int_{\Sphere^{n-1}}\Phi(|\Omega|)\,d\sigma.
\]
For the present theorem, normalize $\int\Phi_\alpha(|\Omega|)\,d\sigma\le 1$.
Then $\int\Phi(|\Omega|)\,d\sigma\lesssim 1$, which suffices above, and
\begin{equation}\label{eq:2.8}
  \sum_i c_iS_i^\alpha\lesssim 1+\int_{\Sphere^{n-1}}\Phi_\alpha(|\Omega|)\,d\sigma
  \lesssim 1.
\end{equation}
We allow the right side of \eqref{eq:2.7} to grow by the input logarithm
appearing in Theorem~\ref{thm:1.1}.

\section{A directional distribution estimate}\label{sec:3}

Choose a nonnegative smooth $\varphi$ supported in $(1/2,8)$ and satisfying
$\varphi\ge 4^{n-1}$ on $[1,4]$. For $\theta\in\Sphere^{n-1}$, define
\[
  D_{j,\theta}u(x)=\int_\R 2^{-j}\varphi(2^{-j}r)u(x-r\theta)\,dr.
\]
For nonnegative $u$ and a measurable assignment of at most $S$ integers
$J(y)$ to each point, let
\[
  V_J^\theta(u)=\left(\sum_j\lvert D_{j,\theta}(u\ind_{\{j\in J(\cdot)\}})\rvert^2\right)^{1/2}.
\]

\begin{lemma}\label{thm:3.1}
Uniformly in $\theta$ and $J$,
\begin{equation}\label{eq:3.1}
  \|V_J^\theta(u)\|_{L^{1,\infty}(\R^n)}\lesssim\sqrt S\,\|u\|_1,\qquad
  \|V_J^\theta(u)\|_2^2\lesssim S\|u\|_2^2,\qquad
  \|V_J^\theta(u)\|_1\lesssim S\|u\|_1.
\end{equation}
\end{lemma}

\begin{proof}
The last estimate follows by replacing the square sum by the absolute sum.
Young's inequality in each component proves the second. For the first,
work on a line parallel to $\theta$, initially with finitely many components.
The diagonal convolution kernel $K(r)$ acting on $\ell^2$ has entries
$2^{-j}\varphi(2^{-j}r)$, hence
\[
  \|K'(r)\|_{\mathrm{op}}\le C|r|^{-2},\qquad r\ne 0.
\]
For vector input $U$, decompose at height $h$ using maximal dyadic intervals
with average of $\|U\|_{\ell^2}$ above $h$. Replacing $U$ on each interval
by its vector average yields a good part with squared $L^2$-norm at most
$2h\|U\|_{L^1(\ell^2)}$. The $L^2$ operator bound follows componentwise.
For each mean-zero remainder $B_I$, subtract $K(x-c_I)$ from $K(x-y)$,
where $c_I$ is the center of $I$. Outside $3I$, the difference is bounded
in operator norm by $C|I|\,|x-c_I|^{-2}$ for $y\in I$. Integration and
summation cost at most $C\|U\|_{L^1(\ell^2)}$, and the enlarged intervals
have total length at most $3\|U\|_{L^1(\ell^2)}/h$. Chebyshev's inequality
proves the line estimate. Integrate the distribution in the orthogonal
variables, use $\|U(y)\|_{\ell^2}\le\sqrt S\,u(y)$, and pass to the limit.
\end{proof}

\begin{lemma}[Integrated large values]\label{thm:3.2}
If $0\le u\le 2^k\lambda$, $k\ge 0$, and $\eta=2^{-k}\sqrt S\,\lambda$, then
\begin{equation}\label{eq:3.2}
  \int_{\R^n}(V_J^\theta(u)-\eta)_+\,dx
  \lesssim\min\{S,\sqrt S(1+k)\}\|u\|_1.
\end{equation}
\end{lemma}

\begin{proof}
The first bound is immediate from Lemma~\ref{thm:3.1}. In the distribution
integral from $\eta$ to $R=2^k\sqrt S\,\lambda$, use weak type, at cost
$C\sqrt S\,\|u\|_1\log(R/\eta)$. Above $R$, the squared $L^2$ estimate costs
\[
  CS\|u\|_2^2/R\le C\sqrt S\,\|u\|_1.
\]
Combining the two ranges proves the second bound.
\end{proof}

The proof of Theorem~\ref{thm:1.1} will integrate only the excess above
direction-dependent thresholds. A triangle inequality for weak $L^1$ over
infinitely many directions would be invalid.

\section{Summing the angular levels}\label{sec:4}

\begin{proof}[Proof of Theorem~\ref{thm:1.1}]
Assume the normalization in \eqref{eq:2.8}. Let
\[
  u_0=b_0\ind_{\{b_0\le\lambda\}},\qquad
  u_k=b_0\ind_{\{2^{k-1}\lambda<b_0\le 2^k\lambda\}}\quad(k\ge 1).
\]
Use $V_{J_i}^\theta$ for the expression in Section~\ref{sec:3}, with
$J=J_i$ and $S=S_i$. Polar coordinates and Minkowski's inequality in
$\ell^2$ give
\begin{equation}\label{eq:4.1}
  \|(B_j(x))_j\|_{\ell^2}\le
  \sum_{i,k}c_i\int_{\Sphere^{n-1}}\lvert a_i(\theta)\rvert V_{J_i}^\theta(u_k)(x)\,d\sigma(\theta).
\end{equation}
Indeed, $2^{-jn}r^{n-1}\le 2^{-j}\varphi(2^{-j}r)$ on the radial shell.

Split each $V_{J_i}^\theta(u_k)$ at $\eta=2^{-k}\sqrt{S_i}\,\lambda$.
The lower pieces together are bounded pointwise by
\[
  2\lambda\sum_i c_i\sqrt{S_i}\lesssim\lambda.
\]
By Tonelli's theorem and Lemma~\ref{thm:3.2}, the excess has integral at most
\begin{equation}\label{eq:4.2}
  C_n\sum_{i,k}c_i\min\{S_i,\sqrt{S_i}(1+k)\}\|u_k\|_1
  \lesssim\sum_k(1+k)^\delta\|u_k\|_1.
\end{equation}
Here
\[
  \min(X,Y)\le X^{1-\delta}Y^\delta,\qquad 1-\delta/2=\alpha,
\]
so \eqref{eq:2.8} applies.

Put $P(v)=v(1+\log_+v)^\delta$. The last sum in \eqref{eq:4.2} is at most
\[
  C_n\lambda\int_{\R^n}P(b_0/\lambda)\,dx.
\]
On each bad cube, $b_0\le |f|+2^n\lambda$, and
$P(v+2^n)\lesssim P(v)+1$. The cube measure bound thus gives
\[
  \int_{\R^n}P(b_0/\lambda)\,dx\lesssim\int_{\R^n}P(|f|/\lambda)\,dx.
\]
Chebyshev's inequality and the reduction in Section~\ref{sec:2} now prove
\[
  |\{\mu_\Omega f>C_n\lambda\}|\lesssim\int_{\R^n}P(|f|/\lambda)\,dx.
\]
Rescale the threshold using $P(C_nv)\lesssim P(v)$, then restore
$A=\|\Omega\|_{\Phi_\alpha}$ by homogeneity. The zero kernel is immediate.
\end{proof}

\begin{remark}\label{thm:4.1}
The argument separates three different operations: far scales are estimated
before angular averaging; intermediate scales are dominated by directional
square functions; and only the integrated excess above the thresholds is
summed over directions. This ordering is essential to the logarithmic
trade-off in \eqref{eq:1.5}.
\end{remark}

\section{A finite system of conditional expectations}\label{sec:5}

\subsection{The two thresholds}\label{sec:5.1}
On the uniform probability space $\{-1,1\}^\nu$, let $r_j$ be the $j$th
coordinate. Write $\mathcal{P}_I$ for the operator that keeps the coordinates
in $I$ and averages over all the others. Fix a nonempty finite set $D\subset\Z$
and integers
\[
  a_1<\cdots<a_\nu,\qquad b_h^1\le b_h^0\quad(1\le h\le\nu).
\]
We require agreement at all earlier coordinates:
\begin{equation}\label{eq:5.1}
  \ind_{\{b_h^1\le a_j-d\}}=\ind_{\{b_h^0\le a_j-d\}}
  \qquad(h<j,\ d\in D).
\end{equation}
Fix $d\in D$ and $1\le j\le\nu$. The earlier coordinates retained at this
step form
\[
  I=\{h<j:b_h^0\le a_j-d\}.
\]
Revealing $r_j$ changes the conditional mean by
\[
  \Delta_{dj}F=\mathcal{P}_{I\cup\{j\}}F-\mathcal{P}_IF.
\]
At $j$, the two comparisons differ precisely when $b_j^1\le a_j-d<b_j^0$.
Define
\begin{equation}\label{eq:5.2}
  L_jF=\frac{1}{|D|}\sum_{\substack{d\in D\\ b_j^1\le a_j-d<b_j^0}}\Delta_{dj}F,
  \qquad SF=\left(\sum_{j=1}^\nu\lvert L_jF\rvert^2\right)^{1/2}.
\end{equation}

\begin{lemma}\label{thm:5.1}
For every integer $m\ge 1$, there are data satisfying \eqref{eq:5.1} with
$|D|=2^m$, $\min D\ge 1$, $a_1\ge 1$, and a nonnegative $F$ with $\E F=1$
such that
\begin{equation}\label{eq:5.3}
  \Pp\{SF\ge c_0\sqrt m\}\ge 1/8
\end{equation}
for an absolute constant $c_0>0$.
\end{lemma}

This is a version of the finite construction in
\cite[Proposition 3.1 and Section 3.4]{10}. We give a proof in
Appendix~\ref{sec:A}. The positivity of $D$ and of the $a_j$ is a
normalization. Adding an integer to all $d$ and subtracting it from all
$b_h^u$ preserves every comparison. One may then add the same integer to
all $a_j$ and $b_h^u$.

\subsection{Fourier multipliers on the torus}\label{sec:5.2}
Equip $\T=\R/\Z$ with Haar probability measure. Put
$r(y)=\operatorname{sgn}\cos(2\pi y)$, assigning either sign at the two
zeros. On $\T^\nu$, use $r_j=r(z_j)$ and write $F(z)$ for $F(r_1,\ldots,r_\nu)$.
We keep the notation $\mathcal{P}_I$ for integration over the circle
variables outside $I$. On functions of the signs this agrees with the
preceding definition, since each half-circle has measure $1/2$. The same
convention applies to $\Delta_{dj}$ and $L_j$.

For $u=0,1$, write
\[
  D_j^u g=\frac{1}{|D|}\sum_{\substack{d\in D\\ b_j^u\le a_j-d}}\Delta_{dj}g,
  \qquad D_j^1-D_j^0=L_j.
\]
For $k\in\Z^\nu$, write $e_k(z)=\exp(2\pi ik\cdot z)$ and
$H(k)=\{h:k_h\ne 0\}$. All differences kill constants. For $k\ne 0$,
one has
\begin{equation}\label{eq:5.4}
  D_j^u e_k=
  \begin{cases}
    \dfrac{\#\{d\in D:\max_{h\in H(k)}b_h^u\le a_j-d\}}{|D|}e_k,
      & j=\max H(k),\\
    0, & j\ne\max H(k).
  \end{cases}
\end{equation}
Indeed, $\mathcal{P}_I e_k=e_k$ if $H(k)\subset I$, and is zero otherwise.
Thus $\Delta_{dj}$ keeps $e_k$ precisely when $k\ne 0$ and all other active
coordinates lie in $I=\{h<j:b_h^0\le a_j-d\}$. This forces $j=\max H(k)$.
By \eqref{eq:5.1}, we may use $b_h^u$ at the earlier coordinates. The
restriction in the sum defining $D_j^u$ then tests the last coordinate.

\section{Radial averaging on the torus}\label{sec:6}

\subsection{Two profiles with prescribed moments}\label{sec:6.1}
Fix a nonzero, nonnegative radial function $\psi\in C_c^\infty(\R^{n-1})$
supported in the open unit ball, chosen once in each dimension. Let $s$ be
either $L+1$ or $L+2$, and put
\begin{equation}\label{eq:6.1}
  \rho_s(w)=c_s\psi(w)\operatorname{Re}[(w_1+iw_2)^s],\qquad
  c_s>0,\qquad \int_{\R^{n-1}}\lvert \rho_s(w)\rvert\,dw=1.
\end{equation}
In polar coordinates in the first two variables, the angular factor is
$\cos(s\phi)$. Every polynomial of degree less than $s$ has only lower
angular frequencies. Thus $\rho_s$ annihilates each such polynomial even
after multiplication by any bounded radial function. On the other hand,
\[
  \int w_1^s\rho_s(w)\,dw>0,
\]
since the coefficient of $\cos(s\phi)$ in $\cos^s\phi$ is $2^{1-s}$.

Recall $a(y)=\int_0^1 e^{-2\pi ivy}\,dv$, and define
\begin{equation}\label{eq:6.2}
  M_s(y)=\int_{\R^{n-1}}\rho_s(w)a(yw_1)\,dw.
\end{equation}
Reflection of $w$ gives $M_s(-y)=(-1)^sM_s(y)$. Compact support permits
differentiation on compact subsets of the complex plane, so $M_s$ is entire and
\begin{equation}\label{eq:6.3}
  M_s^{(s)}(0)=\frac{(-2\pi i)^s}{s+1}\int w_1^s\rho_s(w)\,dw\ne 0.
\end{equation}
For real $y$, direct integration and differentiation give
\[
  |a(y)|\le 1,\qquad |a(y)|\le(\pi|y|)^{-1}\ (y\ne 0),\qquad |a'(y)|\le\pi.
\]

\subsection{The action on a sign}\label{sec:6.2}
With $s$ fixed, define on $\T$, for $1\le\tau\le 2$,
\[
  Q_\tau g(y)=\int_{\R^{n-1}}\rho_s(w)\int_0^1 g(y-\tau vw_1)\,dv\,dw,
  \qquad q(y,\tau)=Q_\tau r(y).
\]
The multiplier at frequency $k\in\Z$ is $M_s(\tau k)$. We have $|q|\le 1$
and $q(y+1/2,\tau)=-q(y,\tau)$ almost everywhere. Since
$\widehat r(1)=2/\pi$, Parseval's identity gives
\begin{equation}\label{eq:6.4}
  \kappa_s=\int_{\T}\int_1^2\lvert q(y,\tau)\rvert^2\frac{\,d\tau}{\tau}\,dy
  \ge\frac{4}{\pi^2}\int_1^2\lvert M_s(\tau)\rvert^2\frac{\,d\tau}{\tau}>0.
\end{equation}
The strict inequality follows from analyticity and the nonzero derivative
at zero. The first harmonic gives a lower bound while all harmonics are
retained in $q$.

\subsection{A lower bound on a set of fixed measure}\label{sec:6.3}
For a vector $Y=(Y_j(\tau))$, use the norm
\[
  \|Y\|_{\mathcal H}^2=\sum_{j=1}^\nu\int_1^2\lvert Y_j(\tau)\rvert^2\frac{\,d\tau}{\tau}.
\]
Let $e_j$ be the $j$th coordinate vector in $\R^\nu$. Apply $Q_\tau$ in
coordinate $j$ after $D_j^u$:
\begin{equation}\label{eq:6.5}
  (U_j^u g)(z,\tau)=\int\rho_s(w)\int_0^1(D_j^u g)(z-\tau vw_1e_j)\,dv\,dw.
\end{equation}
By \eqref{eq:5.4} and $|M_s|\le 1$, each frequency occurs in at most one
component with multiplier bounded by one. Applying Parseval and integrating
in $\tau$ yields
\begin{equation}\label{eq:6.6}
  \int_{\T^\nu}\lVert U^u g(z)\rVert_{\mathcal H}^2\,dz\le(\log 2)\|g\|_2^2.
\end{equation}

Let $F$ be given by Lemma~\ref{thm:5.1}. For fixed earlier signs, $L_jF$
takes opposite values at $r_j=\pm 1$ and is independent of the later signs.
Hence $L_jF=r_j B_j$, with $B_j$ a function of the earlier signs only. Put
\[
  V=(SF)^2=\sum_j\lvert B_j\rvert^2,
\]
\[
  X=\|(U^1-U^0)F\|_{\mathcal H}^2
    =\sum_j\lvert B_j\rvert^2\int_1^2\lvert q(z_j,\tau)\rvert^2\frac{\,d\tau}{\tau}.
\]
Condition on the full sign vector. Each $z_j$ is uniform on the appropriate
half-circle, and the two half-circles have the same average of $|q|^2$. Thus
\[
  \E(X\mid r_1,\ldots,r_\nu)=\kappa_s V,\qquad 0\le X\le V.
\]
Where $V>0$, the conditional probability $p$ of $X\ge\kappa_s V/2$ satisfies
$\kappa_s V\le\kappa_s V/2+pV$. In particular, $p\ge\kappa_s/2$.

Choose constants, independent of $m$, by
\[
  \kappa=\min\{\kappa_{L+1},\kappa_{L+2}\},\qquad
  c=\frac{c_0}{8}\sqrt{\kappa/2},\qquad p_*=\kappa/64.
\]
By \eqref{eq:5.3}, $\sqrt X\ge 8c\sqrt m$ on a set of measure at least
$4p_*$. The triangle inequality gives one fixed $u\in\{0,1\}$ for which
$\|U^u F\|_{\mathcal H}\ge 4c\sqrt m$ on a set of measure at least $2p_*$.

The function $F$ is bounded. Convolution with product Fej\'er kernels yields
nonnegative trigonometric polynomials of integral one converging to $F$ in
$L^2$. By the preceding $L^2$ bound and Chebyshev's inequality, choose one
such $P$ with
\[
  |\{z:\|U^u(P-F)(z)\|_{\mathcal H}>2c\sqrt m\}|<p_*.
\]
This proves the following lemma.

\begin{lemma}\label{thm:6.1}
Fix the data of Lemma~\ref{thm:5.1} for $m\ge 1$. For each $s\in\{L+1,L+2\}$,
there are $u\in\{0,1\}$ and a nonnegative trigonometric polynomial $P$ on
$\T^\nu$ of integral one such that
\begin{equation}\label{eq:6.7}
  Y=U^uP,\qquad G=\{z:\|Y(z)\|_{\mathcal H}>c\sqrt m\},\qquad |G|\ge p_*.
\end{equation}
The constants $c,p_*>0$ depend only on $n,L$.
\end{lemma}

\section{The multiplier on a family of equal caps}\label{sec:7}

Rotate coordinates so that $v_0=e_n$. By passing to a smaller concentric
cap, we may assume that $V$ and $-V$ are disjoint. Fix the data supplied by
Lemma~\ref{thm:5.1}, including the normalization $\min D,a_1\ge 1$. We will
let $R\ge 3$ tend to infinity with all these data fixed. Write
\[
  K=\nu+1,\qquad M=1+\max D+a_\nu,\qquad \delta=R^{-KM},
\]
\begin{equation}
  \eta_d=\delta R^{Kd},\qquad \gamma_d=\sqrt{1-\eta_d^2}.\label{eq:7.1}
\end{equation}

\subsection{Coordinates and normalization}\label{sec:7.1}
For each $d\in D$, put
\[
  p_d=\eta_d e_2+\gamma_d e_n,\qquad \ell_d=\gamma_d e_2-\eta_d e_n.
\]
The vectors $p_d$ and $\ell_d$ are orthonormal and perpendicular to $e_1$.
For $|w|<1$ in $\R^{n-1}$, let $h_\delta(w)=\sqrt{1-\delta^2|w|^2}$ and define
\begin{equation}\label{eq:7.2}
  \Theta_d(w)=h_\delta(w)p_d+
  \delta\left(w_1e_1+w_2\ell_d+\sum_{h=3}^{n-1}w_he_h\right).
\end{equation}
For $n=3$, the sum is empty. The tangent projection recovers $\delta w$, so
the map is injective. Its image lies on the sphere. The Gram matrix of its
differential is $\delta^2 I+\delta^4 ww^T/h_\delta^2$, whose determinant is
$\delta^{2(n-1)}/h_\delta^2$.

Choose one of the two profiles in Section~\ref{sec:6}. Define $A_d$ by the
pushforward identity
\begin{equation}\label{eq:7.3}
  \int_{\Sphere^{n-1}}g(p)A_d(p)\,d\sigma(p)=\int g(\Theta_d(w))\rho_s(w)\,dw.
\end{equation}
The Jacobian calculation gives
\[
  \,d\sigma(\Theta_d(w))=\frac{\delta^{n-1}}{\omega_{n-1}h_\delta(w)}\,dw,
  \qquad A_d(\Theta_d(w))=\omega_{n-1}\delta^{1-n}h_\delta(w)\rho_s(w).
\]
The zero extension is smooth because $\rho_s$ is compactly supported inside
the chart. Consequently,
\[
  \|A_d\|_1=1,\qquad \|A_d\|_\infty\le C_{n,L}\delta^{1-n}.
\]
For any polynomial $P_0$ of degree at most $L$, the angular frequencies of
$P_0(\Theta_d(w))$ in the $(w_1,w_2)$-plane have absolute value at most $L$.
Indeed, $h_\delta$ is independent of that angle and each remaining term in a
coordinate is linear in $w$. Since $s>L$, the pushforward identity gives
$\int P_0 A_d\,d\sigma=0$.

The distance from $\Theta_d(w)$ to $p_d$ is $\arcsin(\delta|w|)\le 2\delta$.
The caps of radius $2\delta$ are disjoint for large $R$, since the distance
between distinct centers divided by $\delta$ is at least $|R^{Kd}-R^{Kd'}|$.
Also $\max_d\eta_d\to 0$ and $\min_d\eta_d/\delta\to\infty$. Thus the caps
lie in any prescribed neighborhood of $e_n$ but avoid $e_n$ itself. Each has
measure comparable to $\delta^{n-1}$, so $A_d/C_{n,L}$ is an atom for a
common constant. In particular, with $N=|D|$,
\begin{equation}\label{eq:7.4}
  W_R=\frac1N\sum_{d\in D} A_d,\qquad
  \|W_R\|_1=1,\qquad \|W_R\|_{H^1}\le C_{n,L}.
\end{equation}

\subsection{A finite Fourier sum}\label{sec:7.2}
Fix $u\in\{0,1\}$ and a trigonometric polynomial $P$. They may be arbitrary
in this subsection. Assign a frequency to each coordinate and a time to each
index by
\begin{equation}\label{eq:7.5}
  \zeta_h=\delta^{-1}\left(R^{Ka_h}e_1+R^{Kb_h^u-h}e_2\right),\qquad
  \zeta(k)=\sum_h k_h\zeta_h,\qquad t_j=R^{-Ka_j}.
\end{equation}
As $a_1\ge 1$ and $a_{j+1}\ge a_j+1$, the intervals $[t_j,2t_j]$ are
disjoint and contained in $(0,1)$. For an integrable angular function
$\Lambda$, set
\[
  m_\Lambda(\xi)=\int_{\Sphere^{n-1}}\Lambda(p)a(\xi\cdot p)\,d\sigma(p).
\]
This is the multiplier for $A_1^\Lambda$ with Fourier phase $-2\pi ix\cdot\xi$.
With $P$ included in the definition, write $T_R\Lambda$ for the vector with
components
\begin{equation}\label{eq:7.6}
  (T_R\Lambda)_j(z,\tau)=\sum_k\widehat P(k)e_k(z)m_\Lambda(\tau t_j\zeta(k)),
  \qquad 1\le\tau\le 2.
\end{equation}
Here $\|Z(z)\|_{\mathcal H}^2=\sum_j\int_1^2\lvert Z_j(z,\tau)\rvert^2\,d\tau/\tau$.
The bound $|a|\le 1$ implies
\begin{equation}\label{eq:7.7}
  \sup_{z\in\T^\nu}\lVert (T_R\Lambda)(z)\rVert_{\mathcal H}
  \le\sqrt{\nu\log 2}\,\|\widehat P\|_{\ell^1}\|\Lambda\|_1.
\end{equation}

\begin{lemma}\label{thm:7.1}
Form $Y=U^uP$ with the same profile $\rho_s$ as $W_R$. For $b=0,1$, let
$J^b\Lambda(p)=\Lambda((-1)^b p)$. Then
\begin{equation}\label{eq:7.8}
  \sup_{z\in\T^\nu}\lVert (T_R J^bW_R)(z)-(-1)^{bs}Y(z)\rVert_{\mathcal H}
  \le\frac{C_{n,L}\sqrt{\nu\log 2}}{R}\sum_{k\ne 0}\lVert k\rVert_1|\widehat P(k)|.
\end{equation}
For each fixed $\Lambda\in L^1(\Sphere^{n-1})$ of mean zero,
\[
  \sup_z\lVert (T_R\Lambda)(z)\rVert_{\mathcal H}\longrightarrow 0
  \qquad (R\to\infty).
\]
\end{lemma}

\begin{proof}
Fix $k\ne 0$, $d\in D$, and $j$. The first two coordinates in \eqref{eq:7.2}
are $\delta w_1$ and $\eta_d h_\delta(w)+\gamma_d\delta w_2$. Since
$\eta_d/\delta=R^{Kd}$ and all remaining frequency coordinates vanish,
the exact phase is
\begin{align}
  t_j\zeta(k)\cdot\Theta_d(w)
  &=w_1\sum_{h\in H(k)}k_h R^{K(a_h-a_j)}\notag\\
  &\quad\,\, +(h_\delta(w)+\gamma_d w_2 R^{-Kd})
    \sum_{h\in H(k)} k_h R^{K(b_h^u+d-a_j)-h}.\label{eq:7.9}
\end{align}
Call the left side $X$. Write the two lists of exponents as
\[
  \alpha_h=K(a_h-a_j),\qquad \beta_h=K(b_h^u+d-a_j)-h.
\]
The $\alpha_h$ are distinct multiples of $K$. The $\beta_h$ have distinct
nonzero residues $K-h$ modulo $K$, since $1\le h\le \nu=K-1$. At equality
$b_h^u=a_j-d$, one has $\beta_h=-h<0$. Exceeding the threshold by even one
integer gives $\beta_h\ge K-h\ge 1$. Thus the comparison in \eqref{eq:5.4}
includes its boundary.

Let $E$ be the largest exponent among these two lists for $h\in H(k)$, and
let $l$ be its unique index. Set $C(w)=k_lw_1$ if $E=\alpha_l$, and
$C(w)=k_l$ if $E=\beta_l$. On the unit ball,
\[
  |h_\delta(w)+\gamma_d w_2 R^{-Kd}-1|\le\delta^2+R^{-Kd}\le 2R^{-K}.
\]
After division by $R^E$, replacing the parenthesis by $1$ costs at most
$2\|k\|_1 R^{-K}$. Each remaining exponent other than $E$ is at most
$E-1$. It follows that
\begin{equation}\label{eq:7.10}
  |R^{-E}X-C(w)|\le 4\|k\|_1/R.
\end{equation}

Assume first that $R\ge 8\|k\|_1$. We estimate the integral of
$\rho_s(w)a(\tau X)$ uniformly for $1\le\tau\le 2$.

\medskip
\noindent\emph{Case $E>0$.} This occurs if $\max H(k)>j$ or at least
one threshold fails. If $E=\beta_l$, then $|X|\ge R^E/2$, since $|k_l|\ge 1$.
If $E=\alpha_l$, then $E\ge K\ge 2$. On the set $|w_1|>8\|k\|_1/R$, we
obtain $|X|\ge 4\|k\|_1R^{E-1}$. The integral of $|\rho_s|$ over the omitted
strip is at most $C_{n,L}\|k\|_1/R$, by boundedness and compact support.
Using $|a(\tau X)|\le 1$ on the strip and the reciprocal bound elsewhere
gives an overall bound $C_{n,L}\|k\|_1/R$.

\medskip
\noindent\emph{Case $E<0$.} We have $|X|\le C\|k\|_1/R$. Subtract $a(0)$
using $\int\rho_s=0$. The bound $|a'|\le\pi$ gives the same estimate.

\medskip
\noindent\emph{Case $E=0$.} This is equivalent to $\max H(k)=j$ and
$b_h^u\le a_j-d$ for all $h\in H(k)$. Here $|X-k_jw_1|\le 4\|k\|_1/R$.
The integral differs from $M_s(\tau k_j)$ by at most $8\pi\|k\|_1/R$.

If $R<8\|k\|_1$, the bound $2$ for the difference suffices after increasing
the constant. Reflection of the kernel replaces $X$ by $-X$. The surviving
multiplier then becomes $M_s(-\tau k_j)=(-1)^sM_s(\tau k_j)$. At frequency
zero both sides vanish. Averaging over $d$ gives exactly the coefficient in
\eqref{eq:5.4} times the surviving multiplier, up to the errors just estimated.
Sum these errors with weights $|\widehat P(k)|$ and take the vector norm.
Its time and counting measures together have mass $\nu\log 2$, giving
\eqref{eq:7.8}.

For a fixed integrable kernel $\Lambda$, we first show that $m_\Lambda(\xi)
\to 0$ as $|\xi|\to\infty$. Any sequence tending to infinity in norm has
a subsequence whose directions converge to a unit vector $e$. For
$p\cdot e\ne 0$, the absolute value of $\xi\cdot p$ then tends to infinity.
The exceptional equator has measure zero, and $|\Lambda|$ dominates the
integrand. Dominated convergence along this subsequence proves the assertion
by contradiction.

For fixed $k\ne 0$, write $l=\max H(k)$. The first coordinate of
$t_j\zeta(k)$ has leading term
\[
  k_l R^{K(M+a_l-a_j)},\qquad M+a_l-a_j>0.
\]
Thus its absolute value tends to infinity. The convergence of the
corresponding multipliers is uniform in $\tau\in[1,2]$. The constant term
vanishes by the mean-zero hypothesis on $\Lambda$. There are only finitely
many terms, proving the second assertion.
\end{proof}

\section{Transfer to Euclidean space}\label{sec:8}

\subsection{A localized identity}\label{sec:8.1}
Let $Q_r=[-r,r]^n$ for $r\ge 1$. Fix $\chi\in C_c^\infty(\R^n)$ with
$0\le\chi\le 1$, equal to one on $Q_2$ and supported in $Q_3$. Put
$\chi_r(x)=\chi(x/r)$ and
\[
  Z_R(x)=(\zeta_1\cdot x,\ldots,\zeta_\nu\cdot x)\pmod{\Z^\nu}.
\]
Given $B\ge 1$, use the polynomial of Lemma~\ref{thm:6.1} and define
\[
  g_z(x)=\chi_r(x)P(z+Z_R(Bx)),\qquad I_j=[t_j/B,2t_j/B].
\]
Each $g_z$ is smooth, compactly supported and nonnegative. For $x\in Q_r$,
$t<1$, and $0\le v\le 1$, the point $x-tvp$ lies in $Q_{2r}$. In this
region the cutoff is identically one. For the $k$th Fourier term, translation
by $-tvp$ introduces the factor $\exp(-2\pi i Btv\zeta(k)\cdot p)$. Taking
$t=\tau t_j/B$ gives
\begin{equation}\label{eq:8.1}
  A^\Lambda_{\tau t_j/B}g_z(x)=(T_R\Lambda)_j(z+Z_R(Bx),\tau),
  \qquad x\in Q_r,\quad 1\le\tau\le 2.
\end{equation}
Since $\,dt/t=\,d\tau/\tau$ and the intervals are disjoint, the vector norm
of the right side is $\mu_{\Lambda,I}g_z(x)$, where $I=\bigcup_j I_j$.
The condition $x\in Q_r$ will be used throughout.

\subsection{Averaging over the phase}\label{sec:8.2}
Take $r=1$. Suppose $\|(T_R\Lambda)(z)\|_{\mathcal H}>\lambda$ on a set
of phases of measure at least $p_*$. For each $x\in Q_1$, translation of
the phase preserves Haar measure. By \eqref{eq:8.1} and Tonelli's theorem,
\begin{equation}\label{eq:8.2}
  \int_{\T^\nu}\lvert \{x\in Q_1:\mu_{\Lambda,I}g_z(x)>\lambda\}\rvert\,dz\ge p_*|Q_1|,
  \qquad \int_{\T^\nu}\lVert g_z\rVert_1\,dz=\int_{\R^n}\chi.
\end{equation}
The second identity follows from $\int P=1$. For some $z$, the measure
inside the first integral exceeds
\[
  \frac{p_*|Q_1|\|g_z\|_1}{2\int\chi},
\]
since the integral of this last expression is $p_*|Q_1|/2$. Such a $g_z$
cannot vanish identically. Hence $g=g_z/\|g_z\|_1$ is a nonnegative
smooth test of mass one and
\begin{equation}\label{eq:8.3}
  \|\mu_{\Lambda,(0,1)}g\|_{L^{1,\infty}(\R^n)}
  \ge\|\mu_{\Lambda,I}g\|_{L^{1,\infty}(\R^n)}
  \ge\frac{\lambda p_*|Q_1|}{2\int_{\R^n}\chi}.
\end{equation}
This argument uses only translation invariance of Haar measure and imposes
no arithmetic condition on the frequencies.

\subsection{Both parities for the same average}\label{sec:8.3}

\begin{proof}[Proof of Theorem~\ref{thm:1.3}]
Use the same sign data for $s=L+1$ and $s'=L+2$. Write $W_s,W_{s'}$ for
the cap averages with these profiles and a common $R$. The caps are
independent of $u,P$. Set
\[
  b_0=\int_{\R^{n-1}}\lvert \rho_s+\rho_{s'}\rvert,\qquad W_R=(W_s+W_{s'})/b_0.
\]
The even and odd projections in $w$ are $L^1$ contractions and recover the
two profiles separately. Thus $1\le b_0\le 2$. On each cap, the pushforward
of $(\rho_s+\rho_{s'})/b_0$ has norm one, the required moments and the stated
size bound. This gives the asserted $H^1$ estimate for $W_R$ and, by
reflection, for both parity projections.

Take $\varepsilon=(-1)^s$ and choose $u,P,Y,G$ for $s$ by
Lemma~\ref{thm:6.1}. Apply Lemma~\ref{thm:7.1} to both profiles with this
same $u,P$. Uniformly in $z$, in the norm of $\mathcal H$,
\[
  \frac12(T_R W_s+\varepsilon T_R JW_s)\longrightarrow Y,\qquad
  \frac12(T_R W_{s'}+\varepsilon T_R JW_{s'})\longrightarrow 0.
\]
The second limit follows from $1+\varepsilon(-1)^{s'}=0$. Thus, for
$\Lambda=(W_R+\varepsilon JW_R)/2$, $T_R\Lambda\to Y/b_0$. Interchange
$s,s'$ and use the other test for the opposite parity. For both tests, a
single sufficiently large $R$ gives $\|(T_R\Lambda)(z)\|_{\mathcal H}
>c\sqrt m/4$ on the corresponding $G$, and cap radii below $\eta$. Apply
\eqref{eq:8.3} with $\lambda=c\sqrt m/4$.

Finally, put $\check g(x)=g(-x)$. Since $\mu_{JW,I}g(x)=\mu_{W,I}\check g(-x)$,
for $a>0$,
\[
  |\{\mu_{\Lambda,I}g>a\}|\le |\{\mu_{W,I}g>a\}|+|\{\mu_{W,I}\check g>a\}|.
\]
At least one of $g,\check g$ gives for $W$ half the lower bound in
\eqref{eq:8.3}. As $\log N=m\log 2$, \eqref{eq:1.9} holds in all three
cases with
\[
  c_{n,L}=\frac{c\,p_*|Q_1|}{16\sqrt{\log 2}\int\chi}.
\]
This completes the proof.
\end{proof}

\section{A single angular kernel}\label{sec:9}

\subsection{Choice of parameters}\label{sec:9.1}
We now return to one profile per group of caps. For $i=1,2,\ldots$, put
\begin{equation}\label{eq:9.1}
  \lambda_i=2^{-i},\qquad m_i=4^i i^{2(n+3)}.
\end{equation}
Choose $s_i\in\{L+1,L+2\}$ of the same parity as $i$. Apply
Lemmas~\ref{thm:5.1} and~\ref{thm:6.1} with $m=m_i$. Denote the resulting
polynomial, vector and set by $P_i,Y_i,G_i$. Then
\[
  |G_i|\ge p_*,\qquad \|Y_i(z)\|_{\mathcal H}>c\,2^i i^{n+3}\quad(z\in G_i).
\]
For a vector in group $i$, the squared norm is
$\sum_{j=1}^{\nu_i}\int_1^2\lvert Y_j(\tau)\rvert^2\,d\tau/\tau$. Our choices give
\[
  \lambda_i\sqrt{m_i}=i^{n+3},\qquad i^{-n-2}\lambda_i\sqrt{m_i}=i.
\]
Only the large parameter $R$ in each group remains to be chosen.

In group $i$, denote the corresponding objects $W_R,T_R,Z_R$ by
$W_i,T_i,Z_i$, the times by $t_{ij}$, and the combined frequency at $k$
by $\zeta_i(k)$. Let $F_i$ be the finite Fourier support of $P_i$. The
bound \eqref{eq:7.7} takes the form
\[
  \sup_z\lVert (T_i\Lambda)(z)\rVert_{\mathcal H}\le C_i\|\Lambda\|_1,\qquad
  C_i=\sqrt{\nu_i\log 2}\,\|\widehat P_i\|_{\ell^1}.
\]
All suprema below range over the torus of the test, $\T^{\nu_i}$ for
$T_i$ and $\T^{\nu_h}$ for $T_h$.

Suppose all parameters in groups $h<i$ have been fixed. Put
$\Gamma_i=\sum_{h<i}\lambda_h W_h$, with the empty sum equal to zero.
We choose $R_i$ so that, for both $b=0,1$,
\begin{equation}\label{eq:9.2}
  \begin{aligned}
    \sup_z\lVert (T_i J^b W_i)(z)-(-1)^{ib}Y_i(z)\rVert_{\mathcal H}&\le 1,\\
    \sup_z\lVert (T_i J^b \Gamma_i)(z)\rVert_{\mathcal H}&\le 1,\\
    \sup_z\lVert (T_h J^b W_i)(z)\rVert_{\mathcal H}&\le 1\qquad(h<i).
  \end{aligned}
\end{equation}
For the first inequality, use \eqref{eq:7.8} with the already fixed $P_i$.
For the second, use the last assertion of Lemma~\ref{thm:7.1}, since
$J^b\Gamma_i$ is now a fixed integrable kernel of mean zero.

For the third inequality, the test is fixed while the kernel moves.
For a previous group $h$, set
\[
  D_h=\max\{2t_{hj}|\zeta_h(k)|:1\le j\le\nu_h,\ k\in F_h\}.
\]
After moving the reflection onto $\xi$ and subtracting the value at $e_n$,
we obtain
\begin{align*}
  |m_{J^b W_i}(\xi)|
  &=\lvert\int W_i(p)\bigl[a((-1)^b\xi\cdot p)-a((-1)^b\xi\cdot e_n)\bigr]\,d\sigma(p)\rvert\\
  &\le\pi|\xi|\sup_{p\in\supp W_i}\lvert p-e_n\rvert.
\end{align*}
We used $\int W_i=0$, $\|W_i\|_1=1$, and $|a'|\le\pi$. Thus, for each
fixed $h<i$, the third inequality in \eqref{eq:9.2} follows from
\[
  \sup_z\lVert (T_hJ^bW_i)(z)\rVert_{\mathcal H}
  \le\pi C_hD_h\sup_{p\in\supp W_i}\lvert p-e_n\rvert\longrightarrow 0.
\]
The list of earlier tests at step $i$ is finite.

Choose an open cap $V_i$ centered at $e_n$, of radius less than $2^{-i}$,
with closure contained in $V$, disjoint from all earlier supports, and satisfying
\begin{equation}\label{eq:9.3}
  \sigma(V_i)\le\exp\bigl(-2^{i^2}\bigr).
\end{equation}
This is possible because each earlier support is compact and avoids $e_n$.
We may require that all the new caps lie in $V_i$ and avoid $e_n$.
We also require $\zeta_i(k)\ne 0$ for all $0\ne k\in F_i$, which follows
for large $R_i$ from the unique highest power in the first coordinate.
All requirements hold for every sufficiently large $R_i$, so we can fix
it once and proceed.

\subsection{Preserving all the tests}\label{sec:9.2}
Define
\begin{equation}\label{eq:9.4}
  \Phi=\sum_{i=1}^\infty \lambda_i W_i.
\end{equation}
The combined atomic expansion has coefficient sum at most
$C_{n,L}\sum_i\lambda_i=C_{n,L}$. The supports of the $W_i$ are disjoint,
although the caps $V_i$ need not be. Hence $\|\Phi\|_1=1$. Termwise
integration gives the prescribed moments. The sum is locally finite off
$e_n$, and the closure of the union of the supports can add only $e_n$.
This proves the support and regularity assertions of Theorem~\ref{thm:1.2}.

Fix $i$. The third inequality in \eqref{eq:9.2} at every later step $h>i$
gives $\sup_z\lVert (T_iJ^b W_h)(z)\rVert_{\mathcal H}\le 1$. Apply $T_i$ to
partial sums and use its continuity on $L^1$ to pass to the limit. Splitting
the sum into the earlier groups, the current group and the tail gives
\begin{equation}\label{eq:9.5}
  \sup_z\lVert (T_i J^b\Phi)(z)-2^{-i}(-1)^{ib}Y_i(z)\rVert_{\mathcal H}
   \le 1+2^{-i}+\sum_{h>i}2^{-h}=1+2^{1-i}\le 2.
\end{equation}
By homogeneity, it suffices to take $|\alpha|+|\beta|=1$. For
$\Omega=\alpha\Phi+\beta J\Phi$, combine the two estimates in
\eqref{eq:9.5} at the same phase before taking the norm. For $z\in G_i$,
this gives
\begin{align}
  \|(T_i\Omega)(z)\|_{\mathcal H}
  &\ge 2^{-i}|\alpha+(-1)^i\beta|\|Y_i(z)\|_{\mathcal H}-2\notag\\
  &\ge c|\alpha+(-1)^i\beta|i^{n+3}-2.\label{eq:9.6}
\end{align}
For real coefficients, $\max\{|\alpha+\beta|,|\alpha-\beta|\}=1$. Thus
one parity gives a lower bound tending to infinity on sets of measure at
least $p_*$. Taking arbitrarily large levels in \eqref{eq:8.3} proves
\eqref{eq:1.6}.

The odd projection uses odd $i$, the even projection even $i$. Reflection
preserves atoms and polynomial degrees. The supports of $\Phi,J\Phi$ are
disjoint, so both projections have $L^1$ norm one.

\begin{remark}\label{thm:9.1}
The construction also specifies the logarithmic integrability of $\Phi$.
On $V_i$, let $B_i$ be the set where $|\lambda_i W_i|\ge\lambda_i/(2\sigma(V_i))$.
At most half of the $i$th mass lies outside $B_i$. Since the $B_i$ are
disjoint, for every $\gamma>0$ we get
\[
  \int\lvert \Phi\rvert\log^\gamma(e+|\Phi|)\,d\sigma
  \ge\sum_i\frac{\lambda_i}{2}\log^\gamma\left(e+
          \frac{\lambda_i}{2\sigma(V_i)}\right)=\infty.
\]
Indeed, by \eqref{eq:9.3}, the logarithm is at least $2^{i^2}-(i+1)\log 2$.
For each fixed $\gamma>0$, the $i$th summand is consequently bounded below
by a positive multiple of $2^{-i}2^{\gamma i^2}$ for all sufficiently
large $i$, and these terms tend to infinity. The same conclusion holds for
both parity projections by disjointness. Thus these examples leave the weak
type question under the $L(\log L)^{1/2}$ assumption untouched.
\end{remark}

\section{One input and a common set of divergence}\label{sec:10}

The kernel $\Phi$ and all the data of Section~\ref{sec:9} are now fixed.
We first choose dilations, then phases. In particular, no probabilistic
choice will enter the estimates for interactions between different groups.

\subsection{Separating the time intervals}\label{sec:10.1}
For $S_i\ge1$, set
\[
  g_{i,z}(x)=\chi_i(x)P_i(z+Z_i(S_ix)),\qquad
  I_i=\bigcup_{j=1}^{\nu_i}[t_{ij}/S_i,2t_{ij}/S_i].
\]
By \eqref{eq:8.1} with $r=i$ and $B=S_i$, for every
$\Lambda\in L^1(\Sphere^{n-1})$ we have
\begin{equation}\label{eq:10.1}
  \mu_{\Lambda,I_i}g_{i,z}(x)=\|(T_i\Lambda)(z+Z_i(S_ix))\|_{\mathcal H}
  \qquad (x\in Q_i,\ z\in\T^{\nu_i}).
\end{equation}
Choose $S_i$ successively so that $\sup I_i<2^{-i}$ and
$\sup I_i<\inf I_h$ for every $h<i$. We claim that we can also arrange,
for both $\Psi=\Phi$ and $\Psi=J\Phi$,
\begin{equation}\label{eq:10.2}
  \sup_{\substack{x\in Q_h\\z\in\T^{\nu_i}}}
  \mu_{\Psi,I_h}g_{i,z}(x)\le1\qquad (h<i),
\end{equation}
and
\begin{equation}\label{eq:10.3}
  \sup_{\substack{x\in Q_i\\z\in\T^{\nu_h}}}
  \mu_{\Psi,I_i}g_{h,z}(x)\le1\qquad (h<i).
\end{equation}

For the first inequality, fix $h<i$ and $x\in Q_h$. If $t\in I_h$, then
$\chi_i(x-tvp)=1$, since $t<1$ and $h+1\le2i$. Expand the polynomial.
The zero mode disappears because $\int\Psi=0$. Since $Y_i$ is nonzero
and the differences annihilate constants, $P_i$ has a nonzero frequency.
The choice of $R_i$ ensures that
\[
  d_i=\min\{|\zeta_i(k)|:k\in F_i,\ k\ne0\}>0.
\]
The multipliers in the remaining terms are $m_\Psi(tS_i\zeta_i(k))$.
Since the time measure on $I_h$ is $\nu_h\log 2$, the left side in
\eqref{eq:10.2} is at most
\[
  \sqrt{\nu_h\log 2}\,\|\widehat{P_i}\|_{\ell^1}
  \sup_{|\xi|\ge S_id_i\inf I_h}\lvert m_\Psi(\xi)\rvert.
\]
Here $\inf I_h>0$ is fixed. The decay of the multiplier of a fixed kernel,
proved in Lemma~\ref{thm:7.1}, makes this bound tend to zero as
$S_i\to\infty$.

For the second inequality, let $M_h=\sup_z\,\|\nabla g_{h,z}\|_\infty$,
a finite number since $S_h$ has already been fixed. Subtract $g_{h,z}(x)$
in the integral defining $A_t^\Psi$. The mean value theorem and
$\|\Psi\|_1=1$ give
\[
  |A_t^\Psi g_{h,z}(x)|\le tM_h,\qquad
  \mu_{\Psi,I_i}g_{h,z}(x)\le M_h
  \left(\int_0^{\sup I_i}t\,dt\right)^{1/2}
  =\frac{M_h\sup I_i}{\sqrt 2}.
\]
This tends to zero uniformly in $x,z$. Both estimates hold for all
sufficiently large $S_i$ for each of the finitely many earlier groups.
This proves the claim.

\subsection{Choosing the phases}\label{sec:10.2}
Choose $z_i$ independently with Haar probability measure on the
corresponding tori. On the product probability space, form the
nonnegative sum
\begin{equation}\label{eq:10.4}
  f(x)=\sum_{i=1}^\infty i^{-n-2}g_{i,z_i}(x).
\end{equation}
Since $\int P_i=1$, translation invariance gives
$\E g_{i,z_i}(x)=\chi_i(x)$. Tonelli's theorem yields
\[
  \E\|f\|_1=\sum_{i=1}^\infty i^{-n-2}\int_{\R^n}\chi_i(x)\,dx
    =\sum_{i=1}^\infty i^{-2}\int_{\R^n}\chi(x)\,dx<\infty.
\]
Consequently $f\in L^1$ almost surely.

Fix $x\in\R^n$. Say that $i$ is successful at $x$ when
\[
  z_i+Z_i(S_ix)\in G_i.
\]
Each event depends only on $z_i$ and has probability $|G_i|\ge p_*$.
The events are independent. Applying the second Borel--Cantelli lemma
separately to odd and even indices shows that, almost surely, there are
infinitely many successful indices of each parity.

To reverse the order of the quantifiers, write $\mathbf z$ for the
sequence of phases and let $\mathcal B$ consist of pairs $(x,\mathbf z)$
at which one parity succeeds only finitely often. Each $G_i$ is open
because $Y_i$ is a continuous $\mathcal H$-valued trigonometric
polynomial. Thus $\mathcal B$ is measurable by countable unions and
intersections. For every positive integer $r$,
\[
  \E|\{x\in Q_r:(x,\mathbf z)\in\mathcal B\}|
  =\int_{Q_r}\Pp\{(x,\mathbf z)\in\mathcal B\}\,dx=0.
\]
Intersect the resulting countably many probability-one events with
$\{f\in L^1\}$. Fix a sequence in their intersection. Almost every $x$
has infinitely many successes of both parities, and $x\in Q_i$ for all
sufficiently large $i$.

\subsection{Absolute convergence at every time}\label{sec:10.3}
Let $f_N$ be the first $N$ terms of the nonnegative series for $f$.
For each integer $M\ge1$, Tonelli's theorem and translation invariance give
\[
  \int_{\R^n}\int_{\Sphere^{n-1}}\int_0^M
  (|\Phi(p)|+|\Phi(-p)|)|f(x-rp)|\,dr\,d\sigma(p)\,dx
  =2M\|f\|_1<\infty.
\]
Remove a single null set so that the inner two integrals are finite
for every such $M$. For any $t>0$, choose an integer $M\ge t$ and
change variables $r=tv$. Thus, for each remaining $x$, the two defining
integrals for $\Phi$ and $J\Phi$ converge absolutely for all $t>0$.
Since $0\le f_N\uparrow f$, dominated convergence gives
\begin{equation}\label{eq:10.5}
  A_t^\Psi f_N(x)\longrightarrow A_t^\Psi f(x)
  \qquad (t>0,\ \Psi=\Phi,J\Phi).
\end{equation}

\subsection{Divergence for every nonzero linear combination}\label{sec:10.4}
Let $X$ consist of those $x$ for which the preceding absolute integrability
and the infinitely many successes of each parity hold. This is a
full-measure set. Now fix $x\in X$ and $\Omega=\alpha\Phi+\beta J\Phi$
with $|\alpha|+|\beta|=1$. For any $i$ with $x\in Q_i$, \eqref{eq:10.3}
controls $h<i$, and \eqref{eq:10.2} at step $h$ controls $h>i$. Hence
\[
  \mu_{\Omega,I_i}g_{h,z_h}(x)\le 1\qquad(h\ne i).
\]
By the convergence at every $t>0$ just proved, Fatou's lemma and the
triangle inequality give
\begin{align}
  \mu_{\Omega,I_i}(f-i^{-n-2}g_{i,z_i})(x)
  &\le\liminf_{N\to\infty}\mu_{\Omega,I_i}(f_N-i^{-n-2}g_{i,z_i})(x)\notag\\
  &\le\sum_{h\ne i}h^{-n-2}\le2.\label{eq:10.6}
\end{align}
\enlargethispage{4pt}%
For every successful $i$ with $x\in Q_i$, the phase $z_i+Z_i(S_ix)$
belongs to $G_i$. Applying \eqref{eq:9.6} at this phase gives
\begin{align*}
  \mu_{\Omega,I_i}f(x)
    &\ge i^{-n-2}\mu_{\Omega,I_i}g_{i,z_i}(x)-2\\
    &\ge i^{-n-2}\big(c|\alpha+(-1)^i\beta|i^{n+3}-2\big)-2\\
    &\ge c|\alpha+(-1)^i\beta|i-4.
\end{align*}
Choose the parity for which $|\alpha+(-1)^i\beta|=1$. Along infinitely
many successful indices of that parity, the last expression is $ci-4$.
For any $a>0$, all sufficiently large indices satisfy $x\in Q_i$ and
$\sup I_i<2^{-i}<a$. Thus
\[
  \mu_{\Omega,(0,a)}f(x)=\infty.
\]
Homogeneity gives \eqref{eq:1.7} for every nonzero pair, with the same
$f$ and $X$. This completes the proof of Theorem~\ref{thm:1.2}.

\appendix

\section{A two-step induction for the finite sign model}\label{sec:A}

We prove Lemma~\ref{thm:5.1} using the two thresholds and the stopping
argument of Lai and Mi~\cite[Proposition 3.1 and Section 3]{10}.
We normalize the mean of the input to equal the probability of the
distinguished event. With this choice, the last sign in a block of
auxiliary signs supplies one more term in the square function.

\subsection{The induction hypothesis}\label{sec:A.1}
Let $r_1,\ldots,r_\nu$ be independent symmetric signs and let
$\mathcal P_I$ denote conditional expectation given the signs indexed
by $I$. Take a nonempty finite set $D\subset\Z$ and integers
$a_1<\cdots<a_\nu$ and $b_h^1\le b_h^0$ as in \eqref{eq:5.1}. For
fixed $d\in D$ and $j$, put $I=\{h<j:b_h^0\le a_j-d\}$. The same set
results if we use $b_h^1$. The difference at $j$ is
$\Delta_{dj}W=\mathcal P_{I\cup\{j\}}W-\mathcal P_IW$. The two
thresholds at $j$ determine which directions contribute to $L_jW$
and $SW$, defined as in \eqref{eq:5.2}.

Set
\[
  \kappa=3/64,\qquad C_m=\kappa\sqrt{m/2}.
\]
For every integer $m\ge0$ and every $\varepsilon>0$, we claim that
there are a finite sign space, parameters satisfying \eqref{eq:5.1}
with $|D|=2^m$, an event $E$, and a nonnegative function $U$ such that
\begin{equation}\label{eq:A.1}
  0<b:=\Pp(E)=\E U<\varepsilon,\qquad
  S(U-\theta\ind_E)\ge C_m\quad\text{on }E\quad(0\le\theta\le1/2).
\end{equation}
The same data must work for every $\theta$ in this interval. The
parameter accounts for the contribution of later copies of $U$ when
we stop at the first occurrence of $E$.

For $m=0$, take $D=\{0\}$, $a_j=j$, and $b_j^1=b_j^0=0$. Choose $\nu$
so large that $2^{-\nu}<\varepsilon$. Let $E$ be the event that all
$\nu$ signs are positive and set $U=\ind_E$. Then $S$ vanishes
identically and $C_0=0$.

\subsection{Increasing the probability by stopping at the first occurrence}\label{sec:A.2}
Assume \eqref{eq:A.1} at level $m$ and choose data with $b<1/8$.
Take the least positive integer $q$ for which
\[
  B=1-(1-b)^q\ge1/8.
\]
Since the last increment is at most $b$, we have $1/8\le B<1/4$.
Arrange $q$ independent copies of the system in consecutive blocks,
keeping $D$ fixed. In each successive block, add a common integer to
all $a_j,b_j^0,b_j^1$ so that the $a_j$ remain strictly increasing and
\[
  \min_{j\ \text{in the new block}}a_j-\max D
  \ge\max_{h\ \text{in earlier blocks}}b_h^0.
\]
All comparisons within a block are unchanged. Both thresholds of every
earlier block pass at each coordinate of the new block. Thus
\eqref{eq:5.1} persists, and both conditional expectations in every
new difference retain all earlier blocks.

Denote the copies by $(U_\ell,E_\ell)$ and put
\[
  A_\ell=\bigcap_{h<\ell} E_h^c,\qquad
  V=\sum_{\ell=1}^q\ind_{A_\ell}U_\ell,\qquad
  H=\bigcup_{\ell=1}^q E_\ell.
\]
The sum includes the term at the first occurrence and all terms if
there is no occurrence. By independence,
\[
  \E V=\sum_{\ell=1}^q(1-b)^{\ell-1}b=1-(1-b)^q=\Pp(H)=B.
\]
We claim that the square function of the concatenated system satisfies
\begin{equation}\label{eq:A.2}
  S(V-\eta\ind_H)\ge C_m\quad\text{on }H\qquad(0\le\eta\le1/4).
\end{equation}

Fix a coordinate $j$ in block $\ell$. The event $A_\ell$ is measurable
with respect to both conditioning fields in $\Delta_{dj}$. On $A_\ell$,
first average over all blocks after $\ell$ and put $v=(1-b)^{q-\ell}$.
The contribution of these later blocks to the average of $V$ is
\[
  \ind_{E_\ell^c}\sum_{r=0}^{q-\ell-1}(1-b)^r b=(1-v)\ind_{E_\ell^c},
\]
where the sum is zero for $\ell=q$. The corresponding average of
$\ind_H$ is $1-v+v\ind_{E_\ell}$. Apart from terms depending only on
earlier blocks, the average of $V-\eta\ind_H$ is therefore
\[
  U_\ell+(1-\eta)(1-v)\ind_{E_\ell^c}
  -\bigl[1-(1-\eta)v\bigr]\ind_{E_\ell}.
\]
Each difference annihilates the constant and the terms from earlier
blocks. Thus, on $A_\ell$, the contribution of block $\ell$ to the sum
of squares is exactly the sum of squares in the original system applied to
\[
  U_\ell-\theta\ind_{E_\ell},\qquad \theta=1-(1-\eta)v.
\]
Since $v\ge1-B\ge3/4$ and $\eta\le1/4$, we have $0\le\theta\le7/16<1/2$.
We may now restrict to $A_\ell\cap E_\ell$ and apply \eqref{eq:A.1}
to get a contribution of at least $C_m^2$. The events
$A_\ell\cap E_\ell$ partition $H$, proving \eqref{eq:A.2}.

\subsection{Combining two groups of signs}\label{sec:A.3}
Prepend $k\ge1$ auxiliary signs to this system, one at a time. Each
time choose an integer $a$ smaller than all existing $a_j$ and satisfying
\[
  a-\min D+1\le\min_j a_j-\max D.
\]
Give the new first coordinate the parameters
\[
  b^1=a-\max D,\qquad b^0=a-\min D+1.
\]
Every $d\in D$ satisfies $b^1\le a-d<b^0$ and therefore contributes
at this coordinate. Every later difference retains the new sign
because $b^0\le a_j-d$ at all later coordinates $j$. Let $G$ be the
event that all $k$ auxiliary signs are positive. Thus $g:=\Pp(G)=2^{-k}$,
and $G$ is independent of $V$ and $H$.

Take two independent copies of the enlarged system, calling their
successive coordinate sets $J_1,J_2$. Keep the parameters of the
first group unchanged. For the second group use
\[
  d'=d+K,\qquad a'_j=a_j+T,\qquad (b^u)'=b^u+T-K.
\]
First choose an integer $T$ such that
\[
  \min_{j\in J_2}a'_j>\max_{j\in J_1}a_j,\qquad
  \min_{j\in J_2}a'_j-\max D\ge\max_{h\in J_1}b_h^0.
\]
Let $a_-$ and $a_+$ be the minimum and maximum of all the resulting
$a$-parameters. Neither depends on $K$. Choose an integer
$K>\max D-\min D$ large enough that
\begin{equation}\label{eq:A.3}
  \min_{h\in J_1}b_h^1>a_+-\min(D+K),\qquad
  \max_{h\in J_2}(b_h^0+T-K)\le a_- -\max D.
\end{equation}
The disjoint sets $D$ and $D+K$ now give $2^{m+1}$ directions of
equal weight. For $h<j$, the following table lists the outcomes of
the two comparisons at $h$ with the translated value of $a_j-d$.
An original test uses the data of one group before translation.
\begin{center}
  $\begin{array}{@{}cccc@{}}
    \toprule
    \text{Group of }h & \text{Group of }j & \text{Direction set} & \text{Result}\\
    \midrule
    J_1 & J_1 & D   & \text{Original test in group 1}\\
    J_1 & J_1 & D+K & \text{Both fail}\\
    J_1 & J_2 & D   & \text{Both pass}\\
    J_1 & J_2 & D+K & \text{Both fail}\\
    J_2 & J_2 & D   & \text{Both pass}\\
    J_2 & J_2 & D+K & \text{Original test in group 2}\\
    \bottomrule
  \end{array}$
\end{center}
The third row follows from the choice of $T$. Rows two, four and five
follow from \eqref{eq:A.3}. In the last row both sides of the comparison
are translated by $T-K$. Thus \eqref{eq:5.1} holds for the combined system.

Fix $j\in J_i$. To compute the new difference at $j$, average over the
other group, apply the original $L_j$ in group $i$, and divide by two.
For every function $W$ of the two groups we thus have
\begin{equation}\label{eq:A.4}
  L_j^{\mathrm{new}}W=\frac12 L_j\mathcal P_{J_i}W.
\end{equation}
Indeed, by \eqref{eq:A.3}, the directions of the other group fall
outside the range $b_j^1\le a_j-d<b_j^0$ in the new system. For the
remaining directions, both conditional expectations in $\Delta_{dj}$
average over the other group. If $i=1$, all coordinates of the second
group come later. If $i=2$, the fourth row of the table excludes all
coordinates of the first group. The denominator in the directional
average has doubled from $2^m$ to $2^{m+1}$, giving the factor $1/2$.

\subsection{The additional square and the final normalization}\label{sec:A.4}
Use subscripts to distinguish the two copies and set
\[
  U_*=\frac{2(1-g)}{gB}\ind_{G_1\cap G_2}V_1V_2,
\]
\[
  E_*=(G_1\cap H_1\cap G_2^c)\cup(G_2\cap H_2\cap G_1^c).
\]
Independence and $\E(\ind_{G_i}V_i)=gB$ give
\[
  \E U_*=\frac{2(1-g)}{gB}(gB)^2=2g(1-g)B=\Pp(E_*).
\]
Given the signs in $J_i$, the conditional probability of $E_*$ equals
$(1-g)\ind_{G_i}$ on $H_i$, and $gB$ on $G_i^c$. For $0\le\theta\le1/2$,
absorb the factor $1/2$ in \eqref{eq:A.4} into the input to $L_j$.
This input is
\begin{equation}\label{eq:A.5}
  \frac12\mathcal P_{J_i}(U_*-\theta\ind_{E_*})
  =(1-g)\ind_{G_i}\left(V_i-\frac{\theta}{2}\ind_{H_i}\right)
    -\frac{\theta gB}{2}\ind_{G_i^c}.
\end{equation}

At each point of $E_*$, there is a unique $i$ for which $G_i\cap H_i$
occurs. In this group, every difference following the auxiliary signs
retains $G_i$. On $G_i$, these differences therefore act on
$(1-g)(V_i-\frac{\theta}{2}\ind_{H_i})$. Since $\theta/2\le1/4$,
\eqref{eq:A.2} shows that their squares sum to at least $(1-g)^2C_m^2$
at the chosen point.

Consider the auxiliary sign in position $k$ in the final ordering of
this group. All $2^m$ directions of this group contribute, and each
retains precisely the preceding $k-1$ signs within the group. All
these signs are positive on $G_i$. When computing the difference
in \eqref{eq:A.5}, all coordinates following the $k$th sign must
still be averaged out, even at a point in $H_i$. Hence the two
conditional means, for the positive and negative signs respectively, are
\[
  (1-g)B(1-\theta/2),\qquad -\theta gB/2.
\]
At the point in question the sign is positive, so its difference is
half the difference of these two numbers. Using $B\ge1/8$ and
$\theta\le1/2$, we obtain
\[
  \frac12\bigl[(1-g)B(1-\theta/2)+\theta gB/2\bigr]
  \ge(1-g)\frac{3}{64}=(1-g)\kappa.
\]

Choose $k$ large enough that
\[
  g=2^{-k}\le\frac{1}{2(m+2)},\qquad 2g(1-g)B<\varepsilon.
\]
Then $(1-g)^2(m+2)\ge(1-2g)(m+2)\ge m+1$. Adding the extra square
gives, on $E_*$,
\[
  S_{\mathrm{new}}(U_*-\theta\ind_{E_*})\ge(1-g)\sqrt{C_m^2+\kappa^2}
  =\kappa(1-g)\sqrt{(m+2)/2}\ge C_{m+1}.
\]
Thus \eqref{eq:A.1} holds at level $m+1$ with $2^{m+1}$ directions.

Finally, for the prescribed $m\ge1$, apply the stopping construction
once more at level $m$, with $b<1/8$. Taking $F=V/B$ and $\eta=0$
in \eqref{eq:A.2} gives $F\ge0$, $\E F=1$, and
\[
  \Pp\{SF\ge4C_m\}\ge\Pp\{SF\ge C_m/B\}\ge B\ge1/8.
\]
Thus we may take $c_0=4\kappa/\sqrt{2}$. To arrange $\min D\ge1$,
add the same integer to each $d$ and subtract it from both thresholds
at each coordinate. Then add a common integer to all $a_j,b_j^0,b_j^1$
to arrange $a_1\ge1$. Both translations preserve every comparison.
This proves Lemma~\ref{thm:5.1}.

\section{Angular separation and cancellation in higher dimensions}\label{sec:B}

Let $n\ge3$ and let $\sigma$ be probability surface measure on
$\mathbb S^{n-1}$. Disjoint caps can have identical projections onto
a common tangent axis. This accounts for the lower bounds in the first
and third propositions. The second uses the fact that the span of
two directions has dimension strictly less than $n$.

\subsection{An \texorpdfstring{$L^2$}{L²} estimate for disjoint caps}\label{sec:B.1}

\begin{proposition}\label{thm:B.1}
Fix integers $L,N\ge1$. Let $B_1,\ldots,B_N$ be pairwise disjoint
geodesic caps of equal radius on $\mathbb S^{n-1}$. For each $d$,
let $a_d\in C^\infty(\mathbb S^{n-1})$ satisfy
\[
  \supp a_d\subset B_d,\qquad \|a_d\|_\infty\le\sigma(B_d)^{-1},\qquad
  \int_{\mathbb S^{n-1}}a_d(p)P(p)\,d\sigma(p)=0\quad(\deg P\le L),
\]
where $P$ ranges over polynomials on $\R^n$. The least constant
$C_N$ for which
\begin{equation}\label{eq:B.1}
  \int_1^2\lVert\sum_{d=1}^N A_t^{a_d}h_d\rVert_2^2\frac{\,dt}{t}
  \le C_N\sum_{d=1}^N\lVert h_d\rVert_2^2
\end{equation}
holds for all such caps and functions and all $h_d\in L^2(\R^n)$
satisfies $C_N\simeq N$, with constants depending on $n,L$. The
lower bound persists if the caps must lie in a prescribed nonempty
open cap. In particular, integration over $0<t<\infty$ cannot give
a bound independent of $N$.
\end{proposition}

\begin{proof}
Since $\|A_t^{a_d}h_d\|_2\le\|a_d\|_1\|h_d\|_2\le\|h_d\|_2$,
Cauchy--Schwarz gives $C_N\le N\log2$. For the lower bound, rotate
the prescribed cap to have center $e_n$ and take
\[
  p_d=\cos(5d\delta)e_n+\sin(5d\delta)e_2,\qquad
  \ell_d=-\sin(5d\delta)e_n+\cos(5d\delta)e_2\quad(1\le d\le N).
\]
For sufficiently small $\delta>0$, the caps $B_d$ of radius $2\delta$
about $p_d$ lie in the prescribed cap and their centers are at least
$5\delta$ apart. Use these frames in \eqref{eq:7.2}. With $s=L+1$,
define $A_d$ by
\[
  \int_{\mathbb S^{n-1}}g(p)A_d(p)\,d\sigma(p)
  =\int_{|w|<1}g(\Theta_d(w))\rho_s(w)\,dw
  \qquad (g\in C(\mathbb S^{n-1})).
\]
The geodesic distance to $p_d$ equals $\arcsin(\delta|w|)$. By the
Gram determinant calculation in Section~\ref{sec:7}, the chart has
surface Jacobian $\delta^{n-1}/(\omega_{n-1}\sqrt{1-\delta^2|w|^2})$.
Since $\rho_s$ is smooth and compactly supported in the open unit
ball, $A_d$ is smooth, supported in $B_d$, and bounded by
$C_{n,L}\delta^{1-n}$. At fixed $w_1^2+w_2^2$ and
$w_3,\ldots,w_{n-1}$, the angular frequencies of $P(\Theta_d(w))$
have absolute value at most $L$, whereas $\rho_s$ has only the
frequencies $\pm s$. This gives the required moments. As
$\sigma(B_d)\simeq\delta^{n-1}$, a common constant $C_*=C_*(n,L)$
makes $a_d=A_d/C_*$ satisfy all three conditions.

Recall that $A_t^\Lambda$ has multiplier $m_\Lambda(t\xi)$. Since
$\Theta_d(w)\cdot e_1=\delta w_1$, all $N$ multipliers have the
following common value at $\xi=\delta^{-1}e_1$:
\[
  m_{a_d}(t\delta^{-1}e_1)=\frac{1}{C_*}\int\rho_s(w)
  \int_0^1 e^{-2\pi itvw_1}\,dv\,dw=\frac{M_s(t)}{C_*}.
\]
The entire function $M_s$ has $M_s^{(s)}(0)\ne0$. Hence
$\int_1^2\lvert M_s(t)\rvert^2\,dt/t>0$. By continuity, on a neighborhood $U$
of $\delta^{-1}e_1$ we have
\[
  \int_1^2\lvert\sum_{d=1}^N m_{a_d}(t\xi)\rvert^2\frac{\,dt}{t}
  \ge\frac{N^2}{2C_*^2}\int_1^2\lvert M_s(t)\rvert^2\frac{\,dt}{t}.
\]
The neighborhood may depend on the family. Choose $0\ne h$ with
$\widehat h\in C_c^\infty(U)$ and set $h_d=h$ for every $d$. By
Plancherel's theorem, the left side of \eqref{eq:B.1} is at least
$c_{n,L}N^2\|h\|_2^2$. Dividing by $N\|h\|_2^2$ proves the lower bound.
\end{proof}

\subsection{Two rays with a joint angular weight}\label{sec:B.2}

\begin{proposition}\label{thm:B.2}
Let $W_{p,q}(r,u)$ be jointly measurable for $p,q\in\mathbb S^{n-1}$
and $(r,u)\in\R^2$. In the radial variables, assume that $W$ is $C^1$,
supported in $[1,2]^2$, and satisfies $|W|+|\nabla_{r,u}W|\le D$.
Let $b=\sum_Q b_Q$ be a finite sum over disjoint cubes of side $\rho$
in $\R^n$, with $b_Q=0$ almost everywhere off $Q$, $\int b_Q=0$, and
$\|b_Q\|_1\le\lambda|Q|$. There is no function $\omega(\rho)\to0$ as
$\rho\downarrow0$ for which
\begin{equation}\label{eq:B.2}
  \lVert\iint_{\mathbb S^{n-1}\times\mathbb S^{n-1}}
  \int_1^2\int_1^2 W_{p,q}(r,u)b(x-rp+uq)\,dr\,du\,d\sigma(p)\,d\sigma(q)
  \rVert_{L_x^\infty}\le D\lambda\omega(\rho)
\end{equation}
holds uniformly. This remains true for nonnegative weights, dyadic
$\rho$, and $\lambda=2$.
\end{proposition}

\begin{proof}
The integral is a convolution with a bounded density supported in
$B(0,4)$. Indeed, for fixed $p,r$, the substitution $z=rp-uq$
gives $\,du\,d\sigma(q)=\,dz/(\omega_{n-1}u^{n-1})$, where $1\le u\le2$.

Fix $\rho=2^{-k}$ with $k\ge1$. Partition $[-6,6)^n$ into half-open
cubes $Q$ of side $\rho$. Each center $y_Q$ is nonzero. For
$0<\eta<\rho/4$, put
\[
  b_Q=\frac{|Q|}{|B(y_Q,\eta)|}\ind_{B(y_Q,\eta)}-\ind_Q.
\]
Since the small ball lies in $Q$, $\int b_Q=0$ and $\|b_Q\|_1\le2|Q|$.
Consider the set
\[
  \mathcal A_\eta=\{(p,q)\in\mathbb S^{n-1}\times\mathbb S^{n-1}:
  \dist(y_Q,\operatorname{span}\{p,q\})>2\eta\text{ for every }Q\}.
\]
The distance is the infimum of $|y_Q-\alpha p-\beta q|$ over rational
$\alpha,\beta$, and is therefore measurable. For any fixed $y\ne0$,
almost every $p$ is not parallel to $y$. For each such $p$,
$y\in\operatorname{span}\{p,q\}$ forces
$q\in\operatorname{span}\{p,y\}\cap\mathbb S^{n-1}$, a set of surface
measure zero since $n\ge3$. There are only finitely many centers for
fixed $\rho$. Thus $(\sigma\times\sigma)(\mathcal A_\eta)\to1$ as
$\eta\downarrow0$. Choose $\eta$ so that this measure is at least $1/2$.

Fix a nonnegative $w\in C_c^\infty((1,2))$ of integral one and take
\[
  W_{p,q}(r,u)=\ind_{\mathcal A_\eta}(p,q)w(r)w(u).
\]
The radial bound $D$ depends only on $w$. If $|x|<\eta$ and $W\ne0$,
then $x-rp+uq\in[-6,6)^n$ and, for every $Q$,
\[
  |x-rp+uq-y_Q|\ge\dist(y_Q,\operatorname{span}\{p,q\})-|x|>\eta.
\]
It follows that $b(x-rp+uq)=-1$. The integral in \eqref{eq:B.2}
therefore equals $-(\sigma\times\sigma)(\mathcal A_\eta)$ throughout
$B(0,\eta)$. Its $L^\infty$-norm is at least $1/2$ for every such $\rho$.
\end{proof}

\paragraph*{The corresponding planar estimate}
For comparison, let $n=2$
and $0<\rho\le1/2$. Take the hypotheses of Proposition~\ref{thm:B.2}
and put $\varepsilon=\sqrt{\rho}$. Split the integral $\mathcal U b$
of Section~\ref{sec:1.5} at $\lvert\det(p,q)\rvert=\varepsilon$. For
$d=\lvert\det(p,q)\rvert>\varepsilon$, the substitution $z=rp-uq$ produces the kernel
\[
  K(z)=d^{-1}W((p,-q)^{-1}z),\qquad \|\nabla K\|_\infty\lesssim Dd^{-2},
  \qquad \supp K\subset\{|z|\le4\}.
\]
In $K*b_Q$, subtract the value of the translated kernel at the center
of $Q$. The contributing squares have total area bounded by an absolute
constant. Their sum is bounded by $CD\lambda\rho d^{-2}$. Integration
in $p,q$ costs at most
\[
  CD\lambda\rho\int_{\{\lvert\sin\theta\rvert>\varepsilon\}\cap[0,2\pi]}
  \frac{\,d\theta}{\sin^2\theta}\lesssim D\lambda\rho/\varepsilon.
\]
For $d\le\varepsilon$, put $y=rp$ and $z=y-uq$. Since $1\le r,u\le2$,
the joint measure in $(y,z)$ has bounded density, and
$\lvert\det(y,z)\rvert\le4\varepsilon$. For fixed $z\ne0$, $y$ lies in a disk of
radius two and a strip of width $8\varepsilon/|z|$. The absolute kernel
after integration in $y$ is therefore bounded by
\[
  CD\ind_{\{|z|\le4\}}\min\{1,\varepsilon/|z|\}.
\]
Squares meeting $B(x,2\varepsilon)$ have total area $O(\varepsilon^2)$,
because $\rho\le\varepsilon$. Those meeting $R<|x-y|\le2R$ have
total area $O(R^2)$ for $R\ge2\varepsilon$. Summing over dyadic
multiples $R$ of $\varepsilon$ gives
\[
  \|\mathcal U b\|_\infty\lesssim D\lambda
  \left(\rho/\varepsilon+\varepsilon^2+
  \sum_{\substack{R=2^j\varepsilon\le4\\j\ge1}}\varepsilon R\right)
  \lesssim D\lambda\sqrt\rho.
\]

\subsection{Pairings of annular kernels at orthogonal directions}\label{sec:B.3}

\begin{proposition}\label{thm:B.3}
Fix an integer $L\ge1$, a nonzero nonnegative $\zeta\in C_c^\infty((1/2,2))$,
and a nonnegative smooth function $\varphi$ of integral one supported
in $[-1,1]$. For $x\ne0$ and $t>0$, set
\[
  L_a(x,t)=\frac{a(x/|x|)\zeta(|x|)\ind_{[16,32)}(t)}
  {\omega_{n-1}|x|^{n-1}t}\int_{-1}^1 e^y\varphi(y)\,dy.
\]
Let $B_1,B_2$ be geodesic caps of radius $0<\delta<1/8$ centered at
$e_n,e_2$, respectively. For $d=1,2$, take $a_d\in C^\infty(\mathbb S^{n-1})$
such that, for all polynomials $P_0$ on $\R^n$,
\[
  \supp a_d\subset B_d,\qquad \|a_d\|_\infty\le\sigma(B_d)^{-1},
  \qquad \int a_d(p)P_0(p)\,d\sigma(p)=0\quad(\deg P_0\le L).
\]
Let $b=\sum_P b_P$ be a finite sum over disjoint axis-parallel boxes
of length $1/2$ along $e_n$ and $\delta/2$ in every other direction,
with $b_P=0$ almost everywhere off $P$, $\int b_P=0$, and
$\|b_P\|_1\le\lambda|P|$. There is no function $\omega(\delta)\to0$
as $\delta\downarrow0$ such that
\begin{equation}\label{eq:B.3}
  |\langle L_{a_1}*b,L_{a_2}*b'\rangle|_{L^2(\,dx\,dt/t)}
  \le\lambda\omega(\delta)\|b'\|_1
\end{equation}
uniformly for these data and all $b'\in L^1(\R^n)$. The convolutions
are in $x$, and the pairing is bilinear. The failure holds even with
$\lambda=1$.
\end{proposition}

\begin{proof}
The formula for $L_a$ is exact for the radially smoothed kernel on
this annulus and time interval. Indeed, $re^y\le2e<16$ for
$1/2\le r\le2$ and $|y|\le1$. Thus, for $16\le t<32$,
\[
  \frac{1}{r^n}\int_{-1}^1\varphi(y)\frac{1}{t}\ind_{\{re^y<t\}}\,dy
  =\frac{1}{tr^{n-1}}\int_{-1}^1 e^y\varphi(y)\,dy.
\]
The last integral lies in $[e^{-1},e]$, so no smoothing scale enters
the argument.

Use \eqref{eq:7.2} with $p_1=e_n$, $p_2=e_2$, $\ell_1=e_2$, and
$\ell_2=-e_n$. With $s=L+1$ and $0<\alpha<1/4$, define $A_1,A_2$ by
\[
  \int g(p)A_d(p)\,d\sigma(p)=\int_{|w|<1} g(\Theta_d(\alpha w))\rho_s(w)\,dw
  \qquad (g\in C(\mathbb S^{n-1})).
\]
The supports lie in $B_d$, since $\arcsin(\alpha\delta)<\delta$.
The scale change preserves the angular frequencies $\pm s$ of the
profile, while those of $P_0(\Theta_d(\alpha w))$ have absolute value
at most $L$. The Jacobian gives $\|A_d\|_\infty\lesssim(\alpha\delta)^{1-n}$.
Thus $a_d=A_d/C_\alpha$ satisfy the required conditions with a common
constant depending only on $n,L,\alpha$.

In both charts, $\Theta_d(\alpha w)\cdot e_1=\alpha\delta w_1$. At
spatial frequency $2e_1/\delta$, polar coordinates cancel the factor
$\omega_{n-1}|x|^{n-1}$ in the denominator. With Fourier phase
$-2\pi ix\cdot\xi$, this gives, for $d=1,2$,
\begin{equation}\label{eq:B.4}
  \widehat{L_{A_d}}(2e_1/\delta,t)=\frac{\ind_{[16,32)}(t)}{t}
  \int_{-1}^1 e^y\varphi(y)\,dy
  \int_{1/2}^2\zeta(r)\widehat{\rho_s}(2\alpha re_1)\,dr=:H(t).
\end{equation}
All moments of $\rho_s$ of order less than $s$ vanish, and
$\int w_1^s\rho_s(w)\,dw>0$. Taylor expansion, uniform for $1/2\le r\le2$,
gives
\[
  \lim_{\alpha\downarrow0}\alpha^{-s}
  \int_{1/2}^2\zeta(r)\widehat{\rho_s}(2\alpha re_1)\,dr
  =\frac{(-4\pi i)^s}{s!}\int w_1^s\rho_s(w)\,dw
  \int_{1/2}^2r^s\zeta(r)\,dr\ne0.
\]
Fix $\alpha$ so that $H$ is nonzero, independently of $\delta$.

Tile $\R^n$ by the specified half-open boxes and retain those meeting
$B(0,6)$. Take
\[
  b_P(x)=\ind_P(x)e^{4\pi ix_1/\delta},\qquad
  b'(x)=\ind_{B(0,1)}(x)e^{-4\pi ix_1/\delta}.
\]
Each box spans one full period along $e_1$, hence $\int b_P=0$ and
$\|b_P\|_1=|P|$. On $B(0,3)$, the first convolution uses only the
values of $b$ on $B(0,5)$, where $b$ agrees with the plane wave.
By \eqref{eq:B.4}, it equals $e^{4\pi ix_1/\delta}H(t)/C_\alpha$
on $B(0,3)$. The second convolution vanishes outside $B(0,3)$. Since
$\rho_s(-w)=(-1)^s\rho_s(w)$, formula \eqref{eq:B.4} at the reflected
frequency becomes $(-1)^sH(t)$. Fubini's theorem therefore gives
\[
  \int_{\R^n}e^{4\pi ix_1/\delta}(L_{a_2}*b')(x,t)\,dx
  =(-1)^s|B(0,1)|H(t)/C_\alpha.
\]
Thus, with $\lambda=1$, the left side of \eqref{eq:B.3} equals
\[
  \frac{\|b'\|_1}{C_\alpha^2}\int_{16}^{32}\lvert H(t)\rvert^2\frac{\,dt}{t}.
\]
The factor multiplying $\|b'\|_1$ is positive and independent of $\delta$.
\end{proof}

\begin{remark}\label{thm:B.4}
The failures of \eqref{eq:B.2} and \eqref{eq:B.3} persist if each
$b_Q$ or $b_P$ must be smooth and compactly supported in the
interior of its cube or box. For any fixed finite family, contract
each piece about its center, preserving its integral by the Jacobian
factor, then convolve with a nonnegative smooth approximate identity
of sufficiently small support. This preserves cancellation, does not
increase the $L^1$-norms, and gives arbitrarily small $L^1$ errors.
In \eqref{eq:B.2}, the convolution density is bounded. In \eqref{eq:B.3},
Young's inequality bounds the change in the pairing by the $L^1$
error in $b$ times
\[
  \|L_{a_1}\|_{L^2(\,dx\,dt/t)}
  \|L_{a_2}*b'\|_{L^2(\,dx\,dt/t)}.
\]
Both factors are finite for fixed $\delta$, so each lower bound can
be preserved up to a factor of two.
\end{remark}

\enlargethispage{20pt}
\microtypesetup{protrusion=false}
\mathversion{front}
\addtolength{\linewidth}{2pt}
\addtolength{\hsize}{2pt}
\vspace{11.2pt}
\noindent\textbf{Declaration of AI use.}
During the preparation of this manuscript, the authors used Chat\-GPT
and Kimi to assist with mathematical computations, checking of parts of
the proofs, and language editing. The authors take full responsibility
for the mathematical arguments and the final content of the manuscript.

\vspace{13.97pt}
\noindent\textbf{Acknowledgments.}
J. Chen and D. Fan were partially supported by the National Natural
Science Foundation of China under Grant No. 12571109 (J. Chen and
D. Fan) and Grant No. 12371105 (D. Fan). Additional support was
provided by the National Key R\&D Program of China under Grant
No. 2022YFA1005703.

\vspace{19.8pt}
\noindent
Jiecheng Chen, School of Mathematical Sciences, Zhejiang Normal University,
Jinhua 321004, China.\\
\textit{Email address:} jcchen@zjnu.edu.cn.

\vspace{12pt}
\noindent
Dashan Fan, Department of Mathematical Sciences, University of
Wisconsin--Milwaukee, Milwaukee, WI 53211, USA.\\
\textit{Email address:} fan@uwm.edu.

\vspace{12pt}
\noindent
Fengyou Sun, School of Computer Science and Technology, Zhejiang Normal
University, Jinhua 321004, China.\\
\textit{Email address:} fengyou.sun@zjnu.edu.cn.

\vspace{12pt}
\noindent
Dang Zheng, School of Mathematical Sciences, Zhejiang Normal University,
Jinhua 321004, China.\\
\textit{Email address:} 202520500542@zjnu.edu.cn.

\end{document}